\documentclass[11pt]{article}
\usepackage[T1]{fontenc}
\usepackage{lmodern}
\usepackage{amsmath,amssymb,amsthm,mathtools,mathrsfs,comment}
\usepackage[margin=1in]{geometry}
\usepackage{microtype}
\usepackage[hidelinks]{hyperref}
\usepackage{enumitem}
\allowdisplaybreaks[2]
\setlist[enumerate]{itemsep=3pt,topsep=5pt}
\numberwithin{equation}{section}
\newtheorem{theorem}{Theorem}[section]
\newtheorem{lemma}[theorem]{Lemma}

\newtheorem{proposition}[theorem]{Proposition}

\theoremstyle{remark}

\newcommand{\PP}{\mathbb P}
\newcommand{\EE}{\mathbb E}

\newcommand{\HH}{\mathbb H}
\newcommand{\ind}{\mathbf 1}
\newcommand{\TV}{d_{\mathrm{TV}}}
\newcommand{\chat}{\widehat c_\kappa}

\newcommand{\CR}{{\mathrm{CR}}}
\newcommand{\TL}{{\mathrm{L}}}

\newcommand{\binfty}{\boldsymbol{\infty}}

\newcommand{\R}{\mathbb{R}}
\newcommand{\C}{\mathbb{C}}
\newcommand{\Q}{\mathbb{Q}}

\newcommand{\N}{\mathbb{N}}
\newcommand{\D}{\mathbb{D}}

\newcommand{\pa}{\partial}

\newcommand{\F}{{\mathcal F}}

\def\eps{\varepsilon}
\def\til{\widetilde}
\def\ha{\widehat}
\def\sem{\setminus}
\def\lin{\overline}
\def\ulin{\underline}

\def\Up{\Upsilon}

\def\L{{\mathcal L}}

\newcommand{\BGE}{\begin{equation}}
\newcommand{\BGEN}{\begin{equation*}}
\newcommand{\EDE}{\end{equation}}
\newcommand{\EDEN}{\end{equation*}}

 \DeclareMathOperator{\Cont}{Cont}
 
\DeclareMathOperator{\crad}{crad}
 
\DeclareMathOperator{\dist}{dist} 
 \DeclareMathOperator{\id}{id}

\DeclareMathOperator{\SLE}{SLE}

 \DeclareMathOperator{\Law}{Law}

\title{Boundary Green Functions and Minkowski Content for\\ Chordal SLE with Force Points on the Opposite Side}
\author{Dapeng Zhan\\Michigan State University}
\date{}
\begin{document}
\maketitle

\begin{abstract}
We study chordal $\mathrm{SLE}_\kappa(\underline\rho)$ in the upper half-plane from $w$ to $\infty$, with force points $v_m\le\cdots\le v_1\le w$ and weights satisfying $\rho_1+\cdots+\rho_j>-2$ for $1\le j\le m$. We interpret any force point at $w$ as $w^-$. For $0<\kappa<8$, we derive boundary Green functions at $x>w$ for the reflected conformal radius and the Euclidean distance to the trace. For $4<\kappa<8$, we also derive the Green function for hitting a shrinking real interval centered at $x$. Each of the three Green functions is the corresponding Green function for ordinary chordal $\mathrm{SLE}_\kappa$ multiplied by the same normalized Lauricella $F_D$ function of the cross-ratios $(w-v_j)/(x-v_j)$. In all three cases, we obtain power-law bounds on the relative errors, uniformly over the force-point locations.

For $4<\kappa<8$, we prove that the intersection of the trace with $[w,\infty)$ almost surely admits an atomless $(2-8/\kappa)$-dimensional Minkowski content measure whose intensity has density given by the real-interval Green function. The Minkowski content approximations converge almost surely simultaneously for all compact subintervals of $[w,\infty)$ and in $L^2$ at a power-law rate for each fixed such interval. The exponents in both the Green function and the $L^2$ error estimates can be chosen to depend only on $\kappa$.
\end{abstract}



\section{Introduction and main results}
Fix an integer $m\ge1$. Let $\kappa\in(0,8)$ and $\ulin\rho=(\rho_1,\dots,\rho_m)\in\R^m$ satisfy $\sum_{j=1}^k\rho_j>-2$ for all $1\le k\le m$. Let $\eta$ be chordal
\(
\operatorname{SLE}_\kappa(\rho_1,\ldots,\rho_m)
\)
in $\HH$ from $w$ to $\infty$, with force points $\mathbf v=(v_1,\dots,v_m)$ satisfying $v_m\le\cdots\le v_1\le w$, with every force point equal to $w$ interpreted as $w^-$. By \cite{IG1}, the above conditions on the partial sums of the force weights imply that the continuation threshold is almost surely infinite. The resulting Loewner evolution is almost surely generated by a continuous curve $\eta$ defined for all $t\ge0$, and $\eta(t)\to\infty$ as $t\to\infty$. When discussing geometric properties of $\eta$, we implicitly work on this event of probability one. We write $\PP$ for the underlying probability measure and, from Section~\ref{sec:canonical} onward, for the law of the driving function $W$ of $\eta$ on the canonical path space.

Initially, $\F^\TL$ denotes a right-continuous filtration with respect to which $W$, a Brownian motion $B$, and the force-point processes $V^j$, $1\le j\le m$, satisfy
\BGE
\left\{
\begin{array}{l}
dW_t=\sqrt\kappa\,dB_t+\displaystyle\sum_{j=1}^m\mathbf1_{\{W_t>V^j_t\}}\frac{\rho_j\,dt}{W_t-V^j_t},\quad W_0=w;\\
dV^j_t=\mathbf1_{\{W_t>V^j_t\}}\displaystyle\frac{2\,dt}{V^j_t-W_t},\quad V^j_0=v_j,\quad 1\le j\le m.
\end{array}
\right.
\label{dWV}
\EDE
We have $V^m\le\cdots\le V^1\le W$. We interpret the SDEs in integrated form. In particular, $W-\sqrt\kappa B$ and $V^1,\ldots,V^m$ are absolutely continuous on every compact time interval.

For Theorems~\ref{thm:cr}--\ref{thm:real}, fix a boundary target $x>w$. To describe how the force points enter the three Green functions, define
\BGE\alpha=1-\frac 8\kappa<0,\quad \beta_0=\frac 4\kappa,\quad  \beta_j=\frac{2\rho_j}\kappa,\quad 1\le j\le m, \quad \gamma= \sum_{j=0}^m \beta_j.\label{alphabetagamma}\EDE
Let $F=F_D(\alpha;\beta_1,\dots,\beta_m;\gamma;\cdot)$ be the Lauricella hypergeometric function of type $D$ with the parameters in \eqref{alphabetagamma}, which is analytic in $(-1,1)^m$ (cf.\ \eqref{Lauricella}). Define
\BGE q_j=\frac{w-v_j}{x-v_j},\quad 1\le j\le m,
\qquad
\mathbf q=(q_1,\ldots,q_m).
\label{q}\EDE
\BGE  \Delta_m=\{\mathbf x\in\R^m:0\le x_1\le\cdots\le x_m\le 1\},\quad \Delta_m^{<}=\Delta_m\cap (-1,1)^m. \label{Delta}\EDE
Then $\mathbf q\in\Delta_m^<$. By Lemma~\ref{lem:F} and the partial-sum conditions on $\ulin\rho$, $F|_{\Delta_m^<}$ extends continuously to $\Delta_m$ and is strictly positive there. Writing $\mathbf1=(1,\dots,1)$, we will see that the dependence on the force-point configuration enters all three Green functions through the same factor $F(\mathbf q)/F(\mathbf1)$.

By \emph{ordinary chordal $\SLE_\kappa$}, or \emph{ordinary SLE}, we mean chordal $\SLE_\kappa$ without force points.

Throughout the remainder of the paper, unless otherwise indicated, the constants $C,c\in(0,\infty)$ and the implicit constants in $\lesssim$, $\gtrsim$, $\asymp$, and $O(\cdot)$ depend only on $\kappa$ and $\ulin\rho$, and may change from one occurrence to the next. Subscripts indicate additional dependence. We call a constant a \emph{$\kappa$-constant} if it depends only on $\kappa$.

For a simply connected proper subdomain $\mathcal U$ of $\C$ and $z\in\mathcal U$, let $\crad_{\mathcal U}(z)$ denote the conformal radius of $\mathcal U$ at $z$, i.e., $|f'(0)|$ for any conformal bijection $f:\D\to\mathcal U$ with $f(0)=z$.

Let $T_x$ denote the swallowing time of $x$. On the event $x\notin\eta[0,T_x]$, let $\mathcal U_{T_x}$ be the connected component of $\C\setminus(\eta[0,T_x]\cup(-\infty,w]\cup I_\R(\eta[0,T_x]))$ containing $x$, where $I_\R(z):=\lin z$ and, when $T_x=\infty$, we interpret $\eta[0,T_x]$ as $\eta[0,\infty)$. Then $\mathcal U_{T_x}$ is a simply connected domain symmetric about $\R$, and $\crad_{\mathcal U_{T_x}}(x)>0$. On the complementary event $x\in\eta[0,T_x]$, we set $\crad_{\mathcal U_{T_x}}(x)=0$.

\begin{theorem}[Conformal-radius Green function]\label{thm:cr}
There exists a $\kappa$-constant $\chi>0$ such that
\[ \mathbb P\{\crad_{\mathcal U_{T_x}}(x)<\varepsilon\}=c_\kappa^{\rm cr}\frac{F(\mathbf q)}{F(\mathbf1)}\left(\frac{\varepsilon/4}{x-w}\right)^{|\alpha|}\left[1+O\left(\left(\frac{\varepsilon}{x-w}\right)^\chi\right)\right]\qquad\text{as }\frac{\varepsilon}{x-w}\downarrow0, \]
where
\BGE \label{ckappa0} c_\kappa^{\rm cr}=\frac{\Gamma(12/\kappa)}{\Gamma(8/\kappa)\Gamma(4/\kappa+1)}. \EDE
\end{theorem}

\begin{theorem}[Euclidean-distance Green function]\label{thm:eucl}
There exists a $\kappa$-constant $\chi>0$  such that
\[
\mathbb P\{\operatorname{dist}(x,\eta)<\varepsilon\}=\widehat c_\kappa\frac{F(\mathbf q)}{F(\mathbf1)}\left(\frac{\varepsilon}{x-w}\right)^{|\alpha|}\left[1+O\left(\left(\frac{\varepsilon}{x-w}\right)^\chi\right)\right]\qquad\text{as }\frac{\varepsilon}{x-w}\downarrow0.
\]
Here $\widehat c_\kappa\in(0,\infty)$ is the Euclidean boundary Green constant for ordinary chordal $\mathrm{SLE}_\kappa$ \cite{Lawler}.
\end{theorem}

For $z\in\R$ and $r>0$, write $I(z,r)=[z-r,z+r]$.

\begin{theorem}[Real-interval Green function]\label{thm:real}
Let $4<\kappa<8$. Then there exists a $\kappa$-constant $\chi>0$ such that
\[ \mathbb P\{\eta\cap I(x,\varepsilon)\ne\varnothing\}=c_\kappa^{\mathbb R}\frac{F(\mathbf q)}{F(\mathbf1)}\left(\frac{\varepsilon}{x-w}\right)^{|\alpha|}\left[1+O\left(\left(\frac{\varepsilon}{x-w}\right)^\chi\right)\right]\qquad\text{as }\frac{\varepsilon}{x-w}\downarrow0, \]
where
\[
c_\kappa^{\mathbb R}=\frac{2^{|\alpha|}\Gamma(4/\kappa)}{\Gamma(8/\kappa)\Gamma(1-4/\kappa)}.
\]
\end{theorem}

Let $\L^1$ denote the Lebesgue measure on $\R$. For $S\subset\R$ and $r>0$, let $S^r=\{x\in\R:\dist(x,S)\le r\}$. For $0<d<1$, the $d$-dimensional Minkowski content of $S$ in $\R$ is
\[
\Cont_d^{\R}(S)
:=
\lim_{\eps\downarrow0}
\eps^{d-1}\L^1(S^\eps),
\]
whenever the limit exists. We use the notion of a $d$-dimensional Minkowski content measure from
\cite[Definition~6.3]{Zhan}, with ambient dimension one. A Borel
measure $\mu$ on $\R$ is called a $d$-dimensional Minkowski content
measure of a locally closed set $S\subset\R$ (that is, the intersection of an
open and a closed subset of $\R$) if $\mu$ is carried by
$S$, and for every compact $K\subset S$, $\mu(K)<\infty$, and
\BGE
\mu(\partial_S K)=0\implies \Cont_d^{\R}(K)=\mu(K), \label{paSK}
\EDE
where $\pa_S K$ is the relative boundary of $K$ in $S$.
For each fixed $S$ and $d$, there is at most
one such measure by \cite[Lemma~6.5]{Zhan}. For fixed $d$, we abbreviate
``$d$-dimensional Minkowski content measure'' as MCM.

\begin{theorem}[Boundary Minkowski content]\label{thm:boundary-minkowski-intro}
Let $4<\kappa<8$. Set $d_\partial=2-\frac8\kappa\in(0,1)$ and $S_\partial=\eta\cap[w,\infty)$. Almost surely, the MCM $\mu_\eta$ of $S_\partial$ exists and is atomless, and simultaneously for every compact interval $I\subset[w,\infty)$,
\[ \varepsilon^{d_\partial-1}\mathcal L^1((S_\partial\cap I)^\varepsilon)\longrightarrow\mu_\eta(I)=\Cont^\R_{d_\partial}(S_\partial\cap I),\qquad\text{as }\varepsilon\downarrow0. \]
For each fixed such interval $I$, the convergence also holds in $L^2$. More precisely, there exists a $\kappa$-constant $\chi_2\in(0,d_\partial)$ such that, for all $A \ge \max I-w$ and all $0<\varepsilon\le A$,
\begin{equation}\label{eq:mcm-main-L2-rate} \EE\!\left[\left(\varepsilon^{d_\partial-1}\mathcal L^1((S_\partial\cap I)^\varepsilon)-\mu_\eta(I)\right)^2\right]\lesssim A^{2d_\partial-\chi_2}\varepsilon^{\chi_2}. \end{equation}
Moreover,
\BGE \label{EmuI} \EE[\mu_\eta(I)]=\frac{c_\kappa^{\mathbb R}}{F(\mathbf1)}\int_I(x-w)^\alpha F\!\left(\frac{w-v_1}{x-v_1},\ldots,\frac{w-v_m}{x-v_m}\right)\,dx. \EDE
\end{theorem}

\section*{Relation to earlier work}
For $4<\kappa<8$, Alberts and Sheffield \cite{AlbertsSheffield} used the Doob--Meyer decomposition to construct a conformally covariant measure on the intersection of an ordinary chordal $\SLE_\kappa$ trace with the real line. In the same range of $\kappa$, Lawler \cite{Lawler} proved almost sure convergence of boundary Minkowski content approximations based on Euclidean distance to the full trace. For $0<\kappa<8$, he also established the one-point boundary Green function with a power-law error bound and the two-point boundary Green function for two points on the same side of the starting point. In subsequent joint work with Fakhry \cite{FakhryZhan}, we established the existence and continuity of multi-point boundary Green functions for ordinary chordal SLE, with convergence uniform on compact subsets of the configuration space.

The work most closely related to the present paper is \cite{Zhan}. In our notation, the one- and two-point boundary Green functions studied there concern targets in $(-\infty,v_m)$, beyond all the force points. The boundary exponent in the one-point estimate depends on the total force weight $\rho_\Sigma=\sum_{j=1}^m\rho_j$ and is given by $ \frac{(\rho_\Sigma+2)(2\rho_\Sigma+8-\kappa)}{2\kappa}$.
For $\max\{-2,\kappa/2-4\}<\rho_\Sigma<\kappa/2-2$, the same work established the existence of the MCM of $\eta\cap(-\infty,v_m]$.

In the present paper, the target lies in $(w,\infty)$, on the opposite side of $w$ from the force points. The boundary exponent is $8/\kappa-1$ for every admissible choice of the force weights. Each of the three one-point Green functions is the corresponding ordinary SLE Green function multiplied by $F(\mathbf q)/F(\mathbf1)$. To derive these formulas, we use a differential identity and a positivity result for the Lauricella function $F_D$ obtained in the study of time reversal of multi-force-point SLE \cite{ZhanReversal}. For $4<\kappa<8$, the standing partial-sum conditions alone suffice for the existence of the MCM of $\eta\cap[w,\infty)$.

\section*{Outline}
Section~\ref{sec:Preliminaries} reviews the Loewner and SLE preliminaries, introduces the TL and CR clocks and the canonical path space, and establishes the properties of the Lauricella function used below. Section~\ref{sec:Green} constructs the Green transform in CR time and derives estimates for $J$ and $\mathbf Q$ under the transformed law. In Section~\ref{sec:CR}, we prove quantitative convergence of the law of $J_u$ to a beta distribution and use it to establish the conformal-radius Green function. In Sections~\ref{sec:eucl} and~\ref{sec:interval}, we combine the Green transform with distortion estimates and a comparison with ordinary SLE to derive the Euclidean-distance and real-interval Green functions. Finally, Section~\ref{sec:boundary-minkowski} uses a quantitative two-point estimate to construct the boundary MCM, identify its intensity, and obtain an $L^2$ rate of convergence for its approximations.

\section{Preliminaries}\label{sec:Preliminaries}
\subsection{Deterministic Loewner setup} \label{sec:Loewner}
We now briefly review the theory of chordal Loewner processes. The statements below can be found in \cite{LawlerBook,BerestyckiNorris}, or follow from simple arguments. Let $\HH=\{z\in\C:\Im z>0\}$ and let $I_{\R}$ be the complex conjugation map.

Throughout this subsection, $W:[0,T)\to\R$ denotes a continuous
driving function, where $T\in (0,\infty]$. In Section~\ref{sec:SLE-processes}, $W$ will be
specialized to the driving function of the SLE process. The chordal Loewner maps $g_t$ driven by $W$ are the solutions of
\BGE \label{Loewner}
\frac{\pa}{\pa t}g_t(z)=\frac{2}{g_t(z)-W_t},\qquad g_0(z)=z.
\EDE
For each $z\in\C\sem\{W_0\}$, let $[0,T_z)$ be the maximal solution interval for $t\mapsto g_t(z)$, where $0<T_z\le T$. Set $T_{W_0}=0$. If $0<T_z<T$, then $g_t(z)-W_t\to0$ as $t\uparrow T_z$. For $S\subset\C$ and $t\in[0,T)$, let $K_t^S=\{z\in S:T_z\le t\}$. For each $t$, $K_t^\C$ is compact, and $g_t$ is conformal on $\C\sem K_t^\C$ and satisfies $g_t(z)=z+2t/z+O_{W,t}(|z|^{-2})$ as $z\to\infty$. Since $W$ is real-valued, uniqueness of the Loewner ODE gives
$T_{\bar z}=T_z$ and $g_t(\bar z)=\overline{g_t(z)}$ for $t<T_z$.
Thus $K_t^\C$ is symmetric about $\R$. The chordal Loewner hulls are\footnote{In some literature, $K_t$ is defined to be $K_t^{\lin\HH}$.} $K_t:=K_t^\HH$, $0\le t<T$. The family $(K_t)$ is strictly increasing with $K_0=\varnothing$, and each $g_t$ maps $H_t:=\HH\sem K_t$ conformally onto $\HH$.

By \cite[Proposition~8.4]{BerestyckiNorris}, $\lin{K_t}\cap\R=K_t^\R$ for $t>0$. Since $T_{W_0}=0$, $W_0\in K_t^\R$. For $W_0<x<y$, uniqueness of the Loewner ODE implies that $W_s<g_s(x)<g_s(y)$ as long as both solutions exist, and hence $T_x\le T_y$. Similarly, if $W_0>x>y$, then $T_x\le T_y$. Thus $K_t^\R$ is an interval for every $t\in[0,T)$, with $K_0^\R=\{W_0\}$. Since $K_t^\R=K_t^\C\cap\R$ is compact, it is a compact interval; denote it by $[a_t,b_t]$, where $a_t\le W_0\le b_t$. The symmetry of $K_t^\C$ implies $K_t^\C=K_t\cup[a_t,b_t]\cup I_\R(K_t)$. For $t>0$ and $z\in\R$, $t<T_z$ iff $z\notin[a_t,b_t]$, equivalently iff $z\notin\lin{K_t}$, and equivalently iff $z\notin K_t^\C$.

By reflection symmetry and since $g_t(H_t)=\HH$, there exist $C_t\le O_t$ such that $g_t(\C\sem K_t^\C)=\C\sem[C_t,O_t]$ and $g_t(\R\sem K_t^\R)=\R\sem[C_t,O_t]$. Since $g_t(z)\ne W_t$ whenever $t<T_z$, we have $W_t\notin g_t(\R\sem K_t^\R)$, and hence $C_t\le W_t\le O_t$. Since $g_0=\id$, $C_0=O_0=W_0$. For $t>0$, $C_t<O_t$; otherwise, if $C_t=O_t=:c$, then univalence and the hydrodynamic normalization imply that $g_t^{-1}$ extends across $c$ to a M\"obius map of $\widehat{\C}$, contradicting $g_t^{-1}(z)=z-2t/z+O_{W,t}(|z|^{-2})$. By \cite[proof of Proposition~C.2 and Remark~C.3]{KemppainenSmirnov}, $O_t$ is continuous in $t$, and so is $C_t$ by symmetry.

Suppose there is a continuous curve $\eta:[0,T)\to\lin\HH$ such that, for every $t\in[0,T)$, $H_t$ is the unbounded component of $\HH\sem\eta[0,t]$. Then $\eta$ is called the chordal Loewner trace or the curve generated by $W$. For every $t\in[0,T)$, $g_t^{-1}|_{\HH}$ extends continuously to $\lin\HH$, and $\eta(t)=g_t^{-1}(W_t)\in\lin{H_t}$. In particular, $\eta(0)=W_0$. Since $(H_t)$ is decreasing, $\eta[t,T)\subset\lin H_t$ for every $t$. Since $(K_t)$ is strictly increasing, there does not exist a nondegenerate interval $I\subset [0,T)$ such that $\eta(I)\subset \R$.

We collect several elementary consequences of the preceding trace
description for later use. The statements are geometrically natural.
However, we have not found proofs giving all the details in the
literature. We therefore state them explicitly in the following lemma
and give a full proof.

\begin{lemma} \label{lem:boundary-point-geometry}
Suppose the chordal Loewner curve $\eta$ driven by $W$ exists. Let $x\in\R\sem\{W_0\}$,
$t\in[0,T)$, and $R=\dist(x,\eta[0,t])$.
\begin{enumerate}
\item [(i)] $a_t=\min(\eta[0,t]\cap\R)$, $b_t=\max(\eta[0,t]\cap\R)$, and if $T_x>t$, then $x\not\in\eta[0,t]$.
\item[(ii)] If $T_x\le t$ and $x\notin\eta[0,t]$, then $\dist(x,\eta[0,T))=R>0$, and so $x\notin \eta[0,T)$.
\item[(iii)] If $T_x>t$, then $\dist(x,K^{\C}_t)\ge  R>0$. Hence, $B(x,R)\subset\C\sem K^\C_t$, and $g_t$ is conformal on $B(x,R)$.
\item[(iv)] If $z=\eta(t)\notin\eta[0,t)$, then $T_z=t$ and $\lim_{z'\to z,\,z'\in H_t}g_t(z')=W_t$. Moreover, if $z\in(W_0,\infty)$, then $b_t=z$ and $O_t=W_t$, and if $z\in(-\infty,W_0)$, then $a_t=z$ and $C_t=W_t$.
\end{enumerate}
\end{lemma}

\begin{proof}
All assertions are immediate for $t=0$, since $a_0=b_0=\eta(0)=W_0$, $K_0^\C=\{W_0\}$, and $g_0=\id$. We henceforth assume that $t>0$.

(i) Let $b^\eta_t=\max(\eta[0,t]\cap\R)$. Let $y>b^\eta_t$. Then $\eta[0,t]\cap [y,\infty)=\varnothing$. Let $r=\dist(\eta[0,t],[y,\infty))$. Then $r>0$, and the set $S_{y,r}:=\{z\in\HH:\dist(z,[y,\infty))<r\}$ is connected, unbounded, and disjoint from $\eta[0,t]$. Hence $S_{y,r}\subset H_t$, so $\dist([y,\infty),K_t)\ge r>0$. It follows that $y>b_t$. Letting $y\downarrow b^\eta_t$ gives $b^\eta_t\ge b_t$.

Suppose $b^\eta_t>b_t$. Then $b^\eta_t\notin \lin{K_t}$. So there is $r>0$ such that $B(b^\eta_t,r)\cap K_t=\varnothing$, and hence $B(b^\eta_t,r)\cap\HH\subset H_t\subset \HH\sem \eta[0,t]$, which implies that $\eta[0,t]\cap \HH\cap B(b^\eta_t,r)=\varnothing$. We may choose $s\in[0,t]$ such that $\eta(s)=b^\eta_t$. Since $t>0$, by the continuity of $\eta$, there is a nondegenerate interval $I\subset [0,t]$ such that $\eta(I)\subset B(b^\eta_t,r)$. Since $\eta[0,T)\subset \lin\HH$, from $\eta[0,t]\cap \HH\cap B(b^\eta_t,r)=\varnothing$ we get $\eta(I)\subset \R$, which is impossible. Thus, $b_t=b^\eta_t=\max(\eta[0,t]\cap\R)$. A symmetric argument shows $a_t=\min(\eta[0,t]\cap\R)$.
Finally, if $T_x>t$, then $x\notin [a_t,b_t]$. Since $\eta[0,t]\cap\R\subset[a_t,b_t]$, we get $x\notin \eta[0,t]$.

(ii) Since  $x\notin\eta[0,t]$,   $R>0$.  Since the connected half-disc $B(x,R)\cap\HH$ is disjoint from $\eta[0,t]$, it is contained in a single component of $\HH\sem\eta[0,t]$, and hence  is disjoint from either $K_t$ or $H_t$. From $T_x\le t$ we get $x\in\overline{K_t}$. From $K_t\subset\HH$ we get $B(x,R)\cap\HH\cap K_t=B(x,R)\cap K_t\ne\varnothing$. Thus, the half-disc is disjoint from $H_t$. Since $H_t\subset\HH$, we have $B(x,R)\cap H_t=\varnothing$, and since $B(x,R)$ is open, also $B(x,R)\cap\overline{H_t}=\varnothing$. As $\eta[t,T)\subset\overline{H_t}$, we get $\dist(x,\eta[t,T))\ge R$. Together with $\dist(x,\eta[0,t])=R$, this gives $\dist(x,\eta[0,T))=R>0$, which implies $x\notin\eta[0,T)$.

(iii) From $T_x>t$ we get $x\notin[a_t,b_t]$. So $x>b_t$ or $x<a_t$. By (i), $x\notin \eta[0,t]$, and so $R>0$. Thus, the connected half-disc $B(x,R)\cap\HH$ is either contained in $K_t$ or disjoint from $K_t$. If it were contained in $K_t$, then $x\in\lin{K_t}\cap\R=[a_t,b_t]$, a contradiction. Hence $B(x,R)\cap K_t=(B(x,R)\cap\HH)\cap K_t=\varnothing$, and so $\dist(x,K_t)\ge R$. Since $x\in\R$, $\dist(x,I_\R(K_t))=\dist(x,K_t)\ge R$. Assume $x>b_t$. By (i), $\dist(x,[a_t,b_t])=|x-b_t|\ge \dist(x,\eta[0,t])\ge R$.  Using  $K_t^\C=K_t\cup[a_t,b_t]\cup I_\R(K_t)$, we obtain   $\dist(x,K_t^\C)\ge R$, which implies that $B(x,R)\subset\C\sem K_t^\C$, and so $g_t$ is conformal there. The case $x<a_t$ is analogous.

(iv) Suppose first that $z\in\R$. By symmetry, assume $z>W_0$. By (i), $z\le b_t$, so $T_z\le t$. If $T_z<t$, then (ii) applied at $T_z$ gives $z\notin\eta[0,T)$, a contradiction. Hence $T_z=t$. If $b_t>z$, then by (i), $b_t=\eta(s)$ for some $s<t$, so $b_s\ge b_t>z$, contradicting $T_z=t$. Thus $b_t=z$. Since $W_s\le O_s<g_s(z)$ for $0\le s<t$ and $g_s(z)\to W_t$ as $s\uparrow t$, the continuity of $W$ and $O$ gives $O_t=W_t$.

Suppose now that $z\in\HH$. For every $s<t$, since $z\in\lin H_s$, $z\notin\eta[0,s]$, and $\pa H_s\cap\HH\subset\eta[0,s]$, we have $z\in H_s$. On the other hand, $z\in K_t$ since $z=\eta(t)\in\HH$. Thus $T_z=t$ also in this case.

By \cite[(17) and Proposition~8.2]{BerestyckiNorris} and the local growth property, $\lim_{s\uparrow t}\sup_{z'\in H_t}|g_t(z')-g_s(z')|=0$. Since $g_s$ is continuous at $z$ for every $s<t$ and $g_s(z)\to W_t$ as $s\uparrow t$, it follows that $g_t(z')\to W_t$ as $z'\to z$ within $H_t$.
\end{proof}

\subsection{\texorpdfstring{SLE$_\kappa(\ulin\rho)$ processes}{SLE kappa(rho) processes}}\label{sec:SLE-processes}
We now specialize the deterministic Loewner setup above to the SLE driving function $W$ in \eqref{dWV}, with $W_0=w$, and use the associated force-point processes $V^j$. We retain the notation $g_t$, $K_t$, $K_t^\C$, $a_t$, $b_t$, $C_t$, and $O_t$ for the corresponding Loewner objects.

\medskip
\noindent\textbf{Domain Markov property for $\SLE_\kappa(\ulin\rho)$.}
Let $\tau$ be an $\F^{\TL}$-stopping time. Conditionally on $\F_\tau^{\TL}$, on the event $\{\tau<\infty\}$, the shifted processes $(W_{\tau+s},V_{\tau+s}^1,\ldots,V_{\tau+s}^m)_{s\ge0}$ form the driving and force-point processes of an $\SLE_\kappa(\ulin\rho)$ system started from $(W_\tau,V_\tau^1,\ldots,V_\tau^m)$.
Thus, the Loewner trace driven by $(W_{\tau+s})_{s\ge0}$ a.s.\ exists. We denote this trace by $\widetilde\eta^\tau$ and call it the \emph{restarted trace at $\tau$}.  Let $f_\tau$ denote the continuous extension of $g_\tau^{-1}|_{\HH}$ to $\lin\HH$. Whenever $\widetilde\eta^\tau$ exists, the Loewner composition rule gives
\BGE f_\tau\bigl(\widetilde\eta^\tau(s)\bigr)=\eta(\tau+s),\qquad s\ge0. \label{fut} \EDE

\medskip
Fix the  point $x>w$ appearing in Theorems~\ref{thm:cr}--\ref{thm:real}  through the end of Section~\ref{sec:boundary-Green}. Introduce the following additional processes.
For $0\le t<T_x$, set $X_t=g_t(x)$ and $D_t=g_t'(x)$, and define
\BGE L_t=X_t-O_t ,\quad \Upsilon_t=\frac{L_t}{D_t};\quad R_t=X_t-W_t, \quad J_t=\frac{L_t}{R_t}; \label{RPY}\EDE
\BGE A^j_t=W_t-V^j_t,\quad S^j_t=X_t-V^j_t,\quad Q_t^j=\frac{A_t^j}{S_t^j},\quad \mathbf Q_t=(Q_t^1,\dots,Q_t^m). \label{ASQ}\EDE
Note that $\Upsilon_0=x-w$, $J_0=1$ and $\mathbf Q_0=\mathbf q$.  We may regard $C_t$ as the zero-weight force-point process started from $w^-$. By preservation of the boundary order, we therefore have
\BGE V^m_t\le \cdots\le V^1_t\le C_t\le W_t\le O_t<X_t; \quad \mathbf Q_t\in \Delta_m^<;\label{orderQ} \EDE
\BGE 0<J_t\le 1;\quad D_t,L_t,\Up_t, R_t, S^j_t>0;\quad A^j_t\ge 0.\label{order}\EDE

Loewner's differential equation yields
\BGE dX_t=\frac {2dt}{R_t},\quad  dO_t=\ind_{\{O_t>W_t\}}\frac {2dt}{O_t-W_t},\quad \frac{dD_t}{D_t}=\frac{-2dt}{R_t^2}.
\label{dXDO}\EDE
The equation for $O_t$ requires a little care. By \cite[Lemma~2.5 and the discussion following it]{IG1}, $O_t$ evolves according to the Loewner flow driven by $W_t$, with the equation understood in the integrated sense, and $O_t>W_t$ for Lebesgue-a.e.\ $t$. To simplify the notation, we will omit the indicator functions $\ind_{\{O_t>W_t\}}$ and $\ind_{\{W_t>V^j_t\}}$ in SDEs and ODEs, as well as
their equivalent forms $\ind_{\{J_t<1\}}$, $\ind_{\{A^j_t>0\}}$ and $\ind_{\{Q^j_t>0\}}$.  Define
\BGE \mathcal R(\mathbf x)=\sum_{k=1}^m \rho_k\ind_{x_k\ne 0} \frac{1-x_k}{x_k},\quad \mathbf x=(x_1,\dots,x_m)\in\R^m. \label{mathcalR}\EDE
Using It\^o's calculus, \eqref{dWV}, \eqref{dXDO}, and  $\frac{R_t}{A^j_t}=\frac{1-Q^j_t}{Q^j_t}$ when $A^j_t Q^j_t\ne 0$, we get
\BGE \frac{dD_t}{D_t}=\frac{-2dt}{R_t^2},\quad \frac{dL_t}{L_t}= \frac{-2dt}{R_t^2(1-J_t)},\quad \frac{d\Up_t}{\Up_t}=   \frac{-2 J_t dt}{R_t^2(1-J_t)},\quad \frac{dS^j_t}{S^j_t}=\frac{2(1-Q^j_t)dt}{R_t^2 Q^j_t};\label{dUpt}\EDE
\BGE \frac{dR_t}{R_t}=-\frac{\sqrt\kappa}{R_t}dB_t+\frac 1{R_t^2}  [2-\mathcal R(\mathbf Q_t) ]dt;\label{dRR}\EDE
\BGE \frac{dJ_t}{J_t}=\frac{\sqrt\kappa}{R_t}dB_t+\frac 1{R_t^2} \left[-\frac {2 }{1-J_t} +\kappa-2+\mathcal R(\mathbf Q_t)\right]dt; \label{dJJ}\EDE
\BGE  {dQ^j_t} = \frac{\sqrt\kappa(1-Q^j_t) dB_t}{R_t  }+   \frac{1-Q^j_t}{R_t^2 }  \left[ \frac{2}{Q^j_t} -4+\mathcal R(\mathbf Q_t)\right]dt. \label{dQQ}\EDE

The variable $\Up_t$ has the following conformal-radius interpretation. For $0\le t<T_x$, let $\mathcal U_t$ denote the connected component of $\C\setminus\bigl((-\infty,w]\cup\eta[0,t]\cup I_{\R}\circ\eta[0,t]\bigr)$
that contains $x$, which exists by Lemma~\ref{lem:boundary-point-geometry}~(i).
Since $t<T_x$, $x\notin [a_t,b_t]$. From $x>w$, we get $x>b_t$. Since $H_t$ is the unbounded component of $\HH\setminus\eta[0,t]$, by reflection and Lemma~\ref{lem:boundary-point-geometry}~(i), $H_t\cup I_\R(H_t)\cup(b_t,\infty)$
is the unbounded component of  $\C\setminus\bigl(\eta[0,t]\cup I_\R(\eta[0,t])\cup(-\infty,w]\bigr)$.
It contains $x$, and hence equals $\mathcal U_t$. Since $H_t=\HH\sem K_t$ and $K^\C_t=K_t\cup I_\R(K_t)\cup [a_t,b_t]$, we  get  $(\C\sem K^\C_t)\sem (-\infty,a_t)=H_t\cup I_\R(H_t)\cup(b_t,\infty)=\mathcal U_t$.
Since $g_t$ maps $(\C\sem K^\C_t;(-\infty,a_t),x)$ conformally onto $(\C\sem [C_t,O_t];(-\infty,C_t),X_t)$, it maps $(\mathcal U_t;x)$ conformally onto $(\C\setminus(-\infty,O_t];X_t)$. Hence
$\crad_{\mathcal U_t}(x)=4\frac{X_t-O_t}{D_t}=4\Upsilon_t$.
Since $x>b_t\ge w=\eta(0)$, we have $\dist(x,\pa\mathcal U_t)=\dist(x,\eta[0,t])$. Koebe's $1/4$ theorem then gives
\BGE \dist(x,\eta[0,t])\le \crad_{\mathcal U_t}(x)\le 4\dist(x,\eta[0,t]),\quad 0\le t<T_x. \label{Koebe-t}\EDE

We first work on the event $x\notin\eta[0,T_x]$. Then $\mathcal U_{T_x}$ is a simply connected domain containing $x$. Monotonicity and kernel convergence give $\crad_{\mathcal U_t}(x)\downarrow\crad_{\mathcal U_{T_x}}(x)$ as $t\uparrow T_x$.  Thus, $\Upsilon_{T_x}:=\lim_{t\uparrow T_x}\Upsilon_t$ exists, and
\BGE \crad_{\mathcal U_{T_x}}(x)  =4\Upsilon_{T_x}.
\label{crad=Up}
\EDE
By the definition of $\mathcal U_{T_x}$ and since $w=\eta(0)$, $\dist(x,\pa \mathcal U_{T_x})=\dist(x,\eta[0,T_x])=\dist(x,\eta)$, where the last equality is trivial if $T_x=\infty$, and follows from  Lemma~\ref{lem:boundary-point-geometry}~(ii) if $T_x<\infty$.
Hence Koebe's $1/4$ theorem gives
\BGE \dist(x,\eta)\le \crad_{\mathcal U_{T_x}}(x)\le 4\dist(x,\eta). \label{Koebe}\EDE

On the complementary event, both $\dist(x,\eta)$ and $\crad_{\mathcal U_{T_x}}(x)$ are zero, and hence \eqref{Koebe} still holds.
Let $t_0$ be the first hitting time of $x$. Lemma~\ref{lem:boundary-point-geometry}~(iv) gives $t_0=T_x$, so $\dist(x,\eta[0,t])\downarrow0$ as $t\uparrow T_x$. By \eqref{Koebe-t}, $\crad_{\mathcal U_t}(x)=4\Upsilon_t\downarrow0$ as $t\uparrow T_x$. Thus $\Upsilon_{T_x}:=\lim_{t\uparrow T_x}\Upsilon_t=0$, and \eqref{crad=Up} holds in this case as well.

\begin{lemma} \label{lem:R-quadratic-divergence}
\begin{equation}\label{eq:R-quadratic-divergence}
\PP\left\{\int_0^{T_x}\frac{dt}{R_t^2}=\infty\right\}=1.
\end{equation}
\end{lemma}

\begin{proof}
Set $\Lambda_t=\int_0^tR_r^{-2}\,dr$ and $N_t=\int_0^tR_r^{-1}\,dB_r$, $0\le t<T_x$, so that $\langle N\rangle_t=\Lambda_t$. Put $\Lambda_*=\lim_{t\uparrow T_x}\Lambda_t$ and $E=\{\Lambda_*<\infty\}$. We will show that $\PP(E)=0$. By the convergence theorem for continuous local martingales, $N_t$ has a finite limit as $t\uparrow T_x$ almost surely on $E$. In what follows, we work on $E$ outside a $\PP$-null set.

By \eqref{dUpt}, $d\log S_t^j=2(1-Q_t^j)(Q_t^j)^{-1}\,d\Lambda_t$ in integrated form. Since $0\le Q_t^1\le Q_t^j<1$, we have $d\log(S_t^j/S_t^1)=2[(Q_t^j)^{-1}-(Q_t^1)^{-1}]\,d\Lambda_t\le0$. Since also $S_t^j\ge S_t^1$, each $\log(S_t^j/S_t^1)$ is nonnegative and nonincreasing, and hence has a finite limit as $t\uparrow T_x$.

Applying It\^o's formula to $\log R_t$ and using \eqref{dRR} and the preceding expressions for $d\log S_t^j$, we obtain
\[ \log\frac{R_t}{R_0}+\frac12\sum_{j=1}^m\rho_j\log\frac{S_t^j}{S_0^j}=-\sqrt\kappa\,N_t+\left(2-\frac\kappa2\right)\Lambda_t. \]
Thus the LHS has a finite limit as $t\uparrow T_x$. Put $a=-\frac12\sum_{j=1}^m\rho_j<1$. Since $\log R_t+\frac12\sum_j\rho_j\log S_t^j=\log R_t-a\log S_t^1+\frac12\sum_j\rho_j\log(S_t^j/S_t^1)$, the preceding limits imply that $\log R_t-a\log S_t^1$ has a finite limit as $t\uparrow T_x$. Consequently, there are random constants $0<c(\eta)<C(\eta)<\infty$ such that
\begin{equation}\label{eq:R-S-comparison} c(\eta)(S_t^1)^a\le R_t\le C(\eta)(S_t^1)^a,\qquad 0\le t<T_x. \end{equation}

Since $a<1$, \eqref{eq:R-S-comparison} implies that $R_t/S_t^1\le1/2$, and hence $Q_t^1\ge1/2$, whenever $S_t^1$ is sufficiently large. In this case, $d\log S_t^1\le2\,d\Lambda_t$ by \eqref{dUpt}. Since $S^1$ is nondecreasing and $\Lambda_*<\infty$, it follows that $\sup_{t<T_x}S_t^1<\infty$. Together with $S_t^1\ge S_0^1>0$, \eqref{eq:R-S-comparison} now gives $0<\inf_{t<T_x}R_t\le\sup_{t<T_x}R_t<\infty$.

Since $dt=R_t^2\,d\Lambda_t$, the upper bound on $R$ gives $T_x=\int_0^{T_x}R_t^2\,d\Lambda_t<\infty$. By Section~\ref{sec:Loewner}, $R_t=g_t(x)-W_t\to0$ as $t\uparrow T_x$ on $\{T_x<\infty\}$. In view of the strictly positive lower bound on $R$ obtained above, we conclude that $\PP(E)=0$.
\end{proof}

\subsection{TL  and CR clocks}
We use two clocks throughout the paper: the truncated Loewner (TL) and conformal-radius (CR) clocks, with time parameters $t,u$, respectively. The TL clock is the original Loewner clock stopped at $T_x$, with lifetime $\zeta^{\mathrm{TL}}:=T_x$.

The TL-to-CR time change is
\begin{equation}\label{eq:clock-TL-CR}
u(t):=\mathsf T_{\mathrm{TL}\to\CR}(t):=-\log\frac{\Upsilon_t}{\Upsilon_0}=\int_0^t\frac{2J_r}{R_r^2(1-J_r)}\,dr, \quad 0\le t<T_x.
\end{equation}
The map $t\mapsto u(t)$ is continuous and strictly increasing from $[0,T_x)$ onto $[0,\zeta^{\CR})$, where $\zeta^\CR$ is the CR lifetime defined by
\begin{equation}\label{eq:clock-life-CR}
\zeta^{\CR}:=\lim_{t\uparrow T_x}u(t)=\int_0^{T_x}\frac{2J_r}{R_r^2(1-J_r)}\,dr=-\log\frac{\Upsilon_{T_x}}{\Upsilon_0}.
\end{equation}

The inverse of $u(t)$ is the CR-to-TL time change
\[
t(u):=\mathsf T_{\CR\to\mathrm{TL}}(u):=\inf  \{t<T_x:u(t)\ge u\},\quad 0\le u<\zeta^\CR.
\]
We extend  $t(u)$ to $[0,\infty]$ such that $t(u)\equiv T_x$ on $[\zeta^\CR,\infty]$. Then for each $u\ge 0$, $t(u)$ is an $\F^\TL$-stopping time, and we define $\F^\CR_u=\F^{\TL}_{t(u)}$.

For any continuous TL-time $\F^\TL$-adapted process $\mathcal X$, we use the same symbol after time change:
\begin{equation}\label{convention-CR}
\mathcal X_u:=\mathcal X_{t(u)},\qquad 0\le u<\zeta^{\CR},
\end{equation}
which is $\F^{\CR}$-adapted.

For $0\le u<\zeta^{\CR}$, define, using the continuous
$\F^{\TL}$-adapted version of the It\^o integral,
\begin{equation}\label{CR-BM*}
\widehat B_u=\int_0^{t(u)}\sqrt{\frac{2J_r}{1-J_r}}\,\frac{dB_r}{R_r}.
\end{equation}
Its quadratic variation is $u$ by \eqref{eq:clock-TL-CR}, so $\widehat B$ is an $\F^\CR$-Brownian motion on $[0,\zeta^{\CR})$ by L\'evy's characterization.

In what follows, when passing to CR time, we will generally suppress references to \eqref{eq:clock-TL-CR}, \eqref{convention-CR}, \eqref{CR-BM*}, and the use of It\^o's formula when they are routine.

\begin{lemma}\label{lem:Z-clock}
For $0\le u<\zeta^{\CR}$, $J_u(1-Q_u^1)\le  e^{-u}$.
\end{lemma}
\begin{proof}  By \eqref{RPY}, \eqref{ASQ} and \eqref{eq:clock-TL-CR}, $e^{u(t)}J_t(1-Q^1_t)= \Up_0 D_t/S^1_t$. By \eqref{dUpt}, $D_t/S^1_t$ is nonincreasing in $t$, and so is $e^{u(t)}J_t(1-Q^1_t)$. Thus, $e^{u }J_u(1-Q^1_u)$ is nonincreasing in $u$. The conclusion follows since $J_0(1-Q^1_0)=1-q_1\le 1$.
\end{proof}

\begin{lemma} \label{lem:rho-zeta}
For $n\ge2$, let $\theta_n=\inf\{u<\zeta^{\CR}:J_u\le n^{-1}\} $ with $\inf\varnothing:=\infty$.
Then each $\theta_n$ is an $\F^{\CR}$-stopping time,  and $\PP$-a.s.\ $\theta_n\uparrow\zeta^{\CR}$.
\end{lemma}

\begin{proof}
The stopping-time property follows from the continuity and $\F^{\CR}$-adaptedness of $J$ on $[0,\zeta^{\CR})$, and $(\theta_n)$ is clearly nondecreasing. To prove the asserted convergence, we work on the probability-one event in \eqref{eq:R-quadratic-divergence}. On $\{\zeta^{\CR}<\infty\}$, we   claim that $\liminf_{u\uparrow\zeta^{\CR}}J_u=0$.
Otherwise, for some $\varepsilon>0$ and $u_0<\zeta^{\CR}$, one would have $J_u\ge\varepsilon$ for $u_0\le u<\zeta^{\CR}$. Putting $t_0=t(u_0)$ and using \eqref{eq:clock-life-CR} would give
\[
\zeta^{\CR}-u_0
=\int_{t_0}^{T_x}\frac{2J_r}{R_r^2(1-J_r)}\,dr
\ge 2\varepsilon\int_{t_0}^{T_x}\frac{dr}{R_r^2}
=\infty,
\]
since we are working on the event in
\eqref{eq:R-quadratic-divergence} and $t_0<T_x$. This  contradicts that $\zeta^{\CR}<\infty$. Hence $\theta_n<\zeta^{\CR}$ and $J_{\theta_n}=n^{-1}$ for every $n\ge2$. If $\theta_n\uparrow\theta<\zeta^{\CR}$, continuity gives $J_\theta=0$, contradicting $J>0$ before $\zeta^{\CR}$. Thus $\theta_n\uparrow\zeta^{\CR}$ on $\{\zeta^{\CR}<\infty\}$.

On $\{\zeta^{\CR}=\infty\}$, if $\theta_n=\infty$ for some $n$, then the conclusion is immediate. Otherwise all $\theta_n$ are finite, and if $\sup_n\theta_n<\infty$, the same continuity argument would again give $J_{\sup_n\theta_n}=0$, a contradiction. Hence $\theta_n\uparrow\infty=\zeta^{\CR}$.
\end{proof}

\subsection{Canonical path space}\label{sec:canonical}

To accommodate both the original SLE and its Green transform, we use the path space of \cite[Section~2]{ZhanDecomposition}. Let
\[ \Sigma:=\bigcup_{0<T\le\infty} C([0,T),\R). \]
For $f\in\Sigma$, write $T(f)$ for its lifetime and $W_t(f)=f(t)$ for $0\le t<T(f)$. We identify $C([0,\infty),\R)$ with the set of infinite-lifetime paths in $\Sigma$. For $t\ge0$ and $U\in\mathcal B(\R)$, let
\begin{equation}\label{AtU} E_{t,U}:=\{f\in\Sigma:t<T(f),\ f(t)\in U\}. \end{equation}
Set $\F_t^0=\sigma\{E_{r,U}:0\le r\le t,\ U\in\mathcal B(\R)\}$, $\F^0=(\F_t^0)_{t\ge0}$, and $\F_\infty^0=\bigvee_{t\ge0}\F_t^0$. In the notation of \cite{ZhanDecomposition}, our $\F_\infty^0$ is $\F^0$. From now on, $\F^\TL$ denotes the right-continuous filtration given by $\F_t^\TL=\bigcap_{s>t}\F_s^0$. We do not complete these filtrations with respect to any probability measure.

We now show that $(\Sigma,\F_\infty^0)$ is standard Borel. With $\tanh(\infty)=1$, define a bijection from $\Sigma$ onto $(0,1]\times C([0,1),\R)$ by
\[ f\longmapsto\left(a(f),\,s\mapsto f\bigl(\tanh^{-1}(a(f)s)\bigr)\right),\qquad a(f)=\tanh T(f), \]
where the function space carries the topology of uniform convergence on compact sets. Since $\{T\le t\}=E_{t,\R}^c$, $T$ is an $\F^0$-stopping time, and hence the first coordinate is measurable. For the second coordinate, note that $(f,t)\mapsto f(t)$ is jointly measurable on $\{(f,t):0\le t<T(f)\}$ by approximating $t$ from below by dyadic times. Thus the second coordinate is measurable since the Borel $\sigma$-field on $C([0,1),\R)$ is generated by point evaluations. The inverse map sends $(a,h)$ to $t\mapsto h(\tanh(t)/a)$ on $[0,\tanh^{-1}(a))$ and is measurable by the continuity of the evaluation map on $C([0,1),\R)\times[0,1)$. This proves the claim.

For $z\in\C$, let $T_z(f)$ be the lifetime of the Loewner solution started from $z$ and driven by $f$, as in Section~\ref{sec:Loewner}. Clearly, $T_z\le T$. Like $T$, $T_z$ is an $\F^0$-stopping time and hence also an $\F^\TL$-stopping time. Indeed, on $\{t<T\}$, whether the solution survives up to and including time $t$ depends measurably on $f|_{[0,t]}$ by continuous dependence on the driving function. Thus $\{T_z>t\}\in\F_t^0$.

For $0<r\le\infty$, define the truncation map $K_r:\Sigma\to\Sigma$ by $K_r(f)=f|_{[0,r\wedge T(f))}$. This is the killing map of \cite[Section~2]{ZhanDecomposition}. For a strictly positive random time $\tau$, write $K_\tau(f)=K_{\tau(f)}(f)$.

\begin{lemma}\label{lem}
If $\tau$ is a strictly positive $\F^\TL$-stopping time, then $K_\tau$ is $(\F_\tau^\TL,\F_\infty^0)$-measurable.
\end{lemma}
\begin{proof}
For each generator $E_{t,U}$ in \eqref{AtU}, we have $K_\tau^{-1}(E_{t,U})=E_{t,U}\cap\{t<\tau\}$. Its intersection with $\{\tau\le r\}$ is empty for $r\le t$ and belongs to $\F_r^\TL$ for $r>t$. Thus $K_\tau^{-1}(E_{t,U})\in\F_\tau^\TL$, as required.
\end{proof}

\begin{lemma}\label{lem:stopping-time-killing}
Let $\sigma,\tau$ be strictly positive $\F^\TL$-stopping times with $\tau\le T$. Then
\[ \tau\circ K_\sigma=\tau\wedge\sigma,\qquad K_\tau\circ K_\sigma=K_{\tau\wedge\sigma}. \]
\end{lemma}
\begin{proof}
Fix $f\in\Sigma$ and put $g=K_\sigma(f)$, so that $T(g)=\sigma(f)\wedge T(f)$. For each $0\le t<T(g)$, choose $s\in(t,T(g))$. Since $f$ and $g$ agree on $[0,s]$ and $\{\tau>t\}\in\F_t^\TL\subset\F_s^0$, we have $\tau(g)>t$ if and only if $\tau(f)>t$. As $\tau(g)\le T(g)$, this gives $\tau(g)=\tau(f)\wedge T(g)=\tau(f)\wedge\sigma(f)$, where the last equality uses $\tau(f)\le T(f)$. The second identity follows by restricting $g$ to $[0,\tau(g))$.
\end{proof}

\medskip
\noindent\textbf{Paths with a fixed starting point.}
For $w\in\R$, let $\Sigma(w)=\{f\in\Sigma:f(0)=w\}$.
Since $\Sigma(w)=E_{0,\{w\}}\in\F_0^0$, it is a standard Borel subspace of $\Sigma$. Truncation at any strictly positive time preserves $\Sigma(w)$. For processes started from $w$, we work on $\Sigma(w)$ and retain the notation $\F^0$, $\F^\TL$, $\F_\infty^0$, $E_{t,U}$, and $K_r$ for the corresponding restrictions to $\Sigma(w)$. Lemmas~\ref{lem} and~\ref{lem:stopping-time-killing} hold on $\Sigma(w)$ as well. Indeed, any strictly positive $\F^\TL$-stopping time on $\Sigma(w)$ extends to one on $\Sigma$ by setting it equal to $T$ on the complement of $\Sigma(w)$. This extension preserves the condition $\tau\le T$. Since $x>w$, we have $0<T_x(f)\le T(f)$ for every $f\in\Sigma(w)$ by Section~\ref{sec:Loewner}.

We regard the law $\PP$ of the original SLE driving function as a probability measure on $(\Sigma(w),\F_\infty^0)$ with $\PP\{T=\infty\}=1$. On $\{T=\infty\}$, the restriction of $\F^\TL$ is the right-continuous natural filtration of $W$. As in \cite[Definition~2.1 and Section~2.2]{Zhan}, we realize the force-point processes by
\[ V_t^j=\begin{cases} g_t(v_j), & t<T_{v_j},\\ C_t, & T_{v_j}\le t<T, \end{cases}\qquad 1\le j\le m, \]
where $T_{v_j}=0$ when $v_j=w$. Since $C_t=\sup\{g_t(y):y\in\Q,\ y<w,\ t<T_y\}$ for $t<T$, the processes $V^j$ are adapted to the filtration generated by $W$. Equation~\eqref{dWV} then gives an adapted version of $B$ under $\PP$. We may set $V_t^j$ and $B_t$ equal to zero on $\{T\le t\}$ and take $B_t=0$ if the drift integral in \eqref{dWV} fails to converge absolutely. The original filtration is right-continuous and contains the filtration generated by the original driving function. It therefore contains the pullback of $\F^\TL$ by that driving function. Hence $B$ is an $\F^\TL$-Brownian motion under $\PP$.

For every $f\in\Sigma(w)$, the logarithmic expression in \eqref{eq:clock-TL-CR} defines a continuous, strictly increasing clock $u(t)$ on $[0,T_x)$. Indeed, continuity follows from that of $O_t$, and strict monotonicity follows from the Schwarz lemma since $4\Upsilon_t$ is the conformal radius of $\C\setminus(K_t^\C\cup(-\infty,w])$ viewed from $x$, as in Section~\ref{sec:SLE-processes}, and these domains are strictly decreasing. Since $O_t$ is $\F^0$-adapted by the same argument as for $C_t$, the inverse $t(u)$, extended as before, is an $\F^0$-stopping time for each $u\ge0$, with $t(n)\uparrow T_x$ on all of $\Sigma(w)$.

\subsection{The Lauricella function}
For $a,b_1,\dots,b_m,c\in\R$ with $c\notin\{0,-1,-2,\ldots\}$, the $m$-variable Lauricella hypergeometric function of type $D$ is defined by
\BGE F_D(a;b_1,\dots,b_m;c;\mathbf x)=\sum_{\mathbf n\in\mathbb N_0^m}
\frac{(a)_{|\mathbf n|}\prod_{j=1}^m(b_j)_{n_j}}
     {(c)_{|\mathbf n|}\prod_{j=1}^m (1)_{n_j}}\,
\mathbf x^{\mathbf n},\quad \mathbf x\in (-1,1)^m,\label{Lauricella} \EDE
where $\N_0:=\N\cup\{0\}$, $|\mathbf n|:=\sum_{j=1}^m n_j$, $\mathbf x^{\mathbf n}:=\prod_j x_j^{n_j}$, and $(\cdot)_n$ is the Pochhammer symbol.

\begin{lemma}\label{lem:F}
Recall the sets $\Delta_m$ and $\Delta_m^<$ defined in \eqref{Delta}. If
\BGE
c>(a\vee0)+\sum_{j=k}^m b_j,
\qquad 1\le k\le m+1,
\label{parameterassumption}
\EDE
then $F_D(a;b_1,\dots,b_m;c;\cdot)|_{\Delta_m^<}$ extends to a positive
continuous function on $\Delta_m$. Moreover, writing
$b_\Sigma:=\sum_{j=1}^m b_j$ and $\mathbf 1:=(1,\dots,1)\in\Delta_m$,
\BGE\label{F(1)}
F_D(a;b_1,\dots,b_m;c;\mathbf1)
=
\frac{\Gamma(c)\Gamma(c-a-b_\Sigma)}
{\Gamma(c-a)\Gamma(c-b_\Sigma)}.
\EDE
\end{lemma}
\begin{proof}
The positive continuous extension follows from
\cite[Definition~2.13 and Theorem~2.16]{ZhanReversal}. For $m\ge2$, the last comparison between consecutive coordinates in that theorem should read $x_{m-1}\le x_m$, since the proof explicitly treats the face $x_{m-1}=x_m$.
For $0\le x<1$, grouping terms of equal total degree and using
\[
\sum_{n_1+\cdots+n_m=n}
\prod_{j=1}^m\frac{(b_j)_{n_j}}{(1)_{n_j}}
=
\frac{(b_\Sigma)_n}{(1)_n}
\]
gives $F_D(a;b_1,\dots,b_m;c;x\mathbf1)
={}_2F_1(a,b_\Sigma;c;x)$.
Since \eqref{parameterassumption} implies $c-a-b_\Sigma>0$, letting
$x\uparrow1$ and applying Gauss's identity gives the stated value at
$\mathbf1$.
\end{proof}

By the standing partial-sum assumption and \eqref{alphabetagamma}, $\alpha<0$ and $\sum_{j=0}^k\beta_j>0$ for all $0\le k\le m$. Thus,
\BGE \gamma-(\alpha\vee 0)-\sum_{j=k}^m \beta_j=\sum_{j=0}^m \beta_j-\sum_{j=k}^m \beta_j =\sum_{j=0}^{k-1}\beta_j>0,\quad 1\le k\le m+1. \label{parameterassumptionalpha}
\EDE Recall that $F=F_D(\alpha;\beta_1,\dots,\beta_m;\gamma;\cdot)$.
By Lemma~\ref{lem:F}, $F|_{\Delta_m^<}$ extends to a positive continuous function on $\Delta_m$. By the compactness of $\Delta_m$, $F\asymp 1$ on $\Delta_m$.

\begin{lemma} \label{lem:F-holder} $F$ is H\"older continuous on $\Delta_m$ with exponent $1\wedge |\alpha|$.
\end{lemma}

\begin{proof}
First suppose $\alpha\le-1$. By the differentiation formula for the Lauricella function,
\[
\partial_j F(\mathbf x)=\frac{\alpha\beta_j}{\gamma}F_D(\alpha+1;\beta_1,\ldots,\beta_j+1,\ldots,\beta_m;\gamma+1;\mathbf x).
\]
Since $\alpha+1\le0$, the parameter condition \eqref{parameterassumption} is preserved under these parameter shifts. By Lemma~\ref{lem:F} and the compactness of $\Delta_m$, each $\partial_j F$ is bounded on $\Delta_m^<$. Since $\Delta_m^<$ is convex and $F$ is continuous on $\Delta_m$, this implies that $F$ is Lipschitz continuous on $\Delta_m$, as desired.

Now suppose $-1<\alpha<0$. Put $B_k:=\sum_{j=k}^m\beta_j$ and $B_*:=0\vee B_1\vee\cdots\vee B_m$. For $\mathbf x\in\Delta_m$ and $0<t<1$, write $s_j=1-tx_j$ and $P_{\mathbf x}(t)=\prod_{j=1}^m s_j^{-\beta_j}$. Since $s_1\ge\cdots\ge s_m\ge1-t$, summation by parts gives
\[
\log P_{\mathbf x}(t)=B_1(-\log s_1)+\sum_{k=2}^m B_k\log(s_{k-1}/s_k)\le B_*\log(1/(1-t)),
\]
and hence $P_{\mathbf x}(t)\le(1-t)^{-B_*}$.

For $\mathbf x\in\Delta_m^<$, the binomial expansion gives
\[
P_{\mathbf x}(t)-1=\sum_{\mathbf n\in\N_0^m\sem\{\mathbf0\}}\prod_{j=1}^m\frac{(\beta_j)_{n_j}}{(1)_{n_j}}\,\mathbf x^{\mathbf n}t^{|\mathbf n|}.
\]
Since $|x_j|<1$, the series obtained after division by $t$ converges absolutely and uniformly for $0\le t\le1$. As $\alpha>-1$ and $\gamma-\alpha>0$, termwise integration is justified and gives
\BGE F(\mathbf x)=1+\frac{\Gamma(\gamma)}{\Gamma(\alpha)\Gamma(\gamma-\alpha)}\int_0^1 t^{\alpha-1}(1-t)^{\gamma-\alpha-1}\bigl(P_{\mathbf x}(t)-1\bigr)\,dt. \label{Lau-expr} \EDE
Indeed, for $|\mathbf n|\ge1$,
\[
\frac{\Gamma(\gamma)}{\Gamma(\alpha)\Gamma(\gamma-\alpha)}\int_0^1 t^{\alpha+|\mathbf n|-1}(1-t)^{\gamma-\alpha-1}\,dt=\frac{(\alpha)_{|\mathbf n|}}{(\gamma)_{|\mathbf n|}},
\]
which recovers the corresponding Lauricella coefficient.

Let $\mathbf x,\mathbf y\in\Delta_m^<$ and $h=\|\mathbf x-\mathbf y\|_\infty$. By the boundedness of $F$, it suffices to consider $0<h\le1/2$. By \eqref{Lau-expr},
\BGE |F(\mathbf x)-F(\mathbf y)|\lesssim\int_0^1 (1-u)^{\alpha-1}u^{\gamma-\alpha-1}|P_{\mathbf x}(1-u)-P_{\mathbf y}(1-u)|\,du. \label{F-F} \EDE
Put $A=\gamma-\alpha-B_*$. The parameter condition \eqref{parameterassumption} implies $A>|\alpha|$. Parametrize the line segment joining $\mathbf x$ and $\mathbf y$ by $\mathbf r(s):=(1-s)\mathbf x+s\mathbf y$, $0\le s\le1$. Then $|\pa_s P_{\mathbf r(s)}(t)|\lesssim P_{\mathbf r(s)}(t)t(1-t)^{-1}h$. Using $0<P_{\mathbf x}(1-u)\le u^{-B_*}$ for $\mathbf x\in\Delta_m$, we obtain
\[
(1-u)^{\alpha-1}u^{\gamma-\alpha-1}|P_{\mathbf x}(1-u)-P_{\mathbf y}(1-u)|\lesssim (1-u)^{\alpha-1}u^{A-1}\bigl(((1-u)u^{-1}h)\wedge1\bigr).
\]
Thus, the RHS of \eqref{F-F} is bounded above by a constant times
\[
\int_0^h u^{A-1}\,du+h\int_h^{1/2}u^{A-2}\,du+h\int_{1/2}^1(1-u)^\alpha\,du\lesssim h^{|\alpha|},
\]
where we used $A>|\alpha|$ and $|\alpha|<1$. This proves $|F(\mathbf x)-F(\mathbf y)|\lesssim \|\mathbf x-\mathbf y\|_\infty^{|\alpha|}$ on $\Delta_m^<$, and the continuity of $F$ on $\Delta_m$ completes the proof.
\end{proof}

Define a function $\ell$ on $\Delta_m^<$ by
\begin{equation}\label{eq:ell-multiforce} \ell(\mathbf x)=|\alpha|+\sum_{j=1}^m(1-x_j)\partial_j\log F(\mathbf x),\quad \mathbf x\in \Delta_m^<. \end{equation}

\begin{lemma}\label{lem:ell}
The function $\ell$ extends to a positive H\"older continuous function on $\Delta_m$ with exponent $1\wedge|\alpha|$. Moreover, $\ell(\mathbf1)=|\alpha|$.
\end{lemma}
\begin{proof}
Write
\(
F(\mathbf x)=\sum_{\mathbf n\in\mathbb N_0^m}A_{\mathbf n}\mathbf x^{\mathbf n}\). 
The coefficient of \(\mathbf x^{\mathbf n}\) in
\(
|\alpha| F+\sum_{j=1}^m(1-x_j)\partial_jF
\)
is
\BGE
-(\alpha+|\mathbf n|)A_{\mathbf n}
+
\sum_{j=1}^m(n_j+1)A_{\mathbf n+\mathbf e_j}=-\frac{\beta_0(\alpha+|\mathbf n|)}{\gamma+|\mathbf n|}A_{\mathbf n},
\label{coffA}
\EDE
where we used
\(A_{\mathbf n}
=
\frac{(\alpha)_{|\mathbf n|}\prod_j(\beta_j)_{n_j}}
     {(\gamma)_{|\mathbf n|}\prod_j (1)_{n_j}}
\) and
\(
(n_j+1)A_{\mathbf n+\mathbf e_j}
=
\frac{(\alpha+|\mathbf n|)(\beta_j+n_j)}{\gamma+|\mathbf n|}A_{\mathbf n}\).

Define \(\widetilde F=F_D(\alpha+1;\beta_1,\ldots,\beta_m;\gamma+1;\cdot)
\). Since $(\alpha,\beta_1,\dots,\beta_m,\gamma)$ satisfy \eqref{parameterassumption}, we have \(\gamma+1>(\alpha\vee0)+1+\sum_{j=k}^m\beta_j\ge((\alpha+1)\vee0)+\sum_{j=k}^m\beta_j\) for \(1\le k\le m+1\). Thus, by Lemma~\ref{lem:F} and the compactness of $\Delta_m$, $\til F|_{\Delta_m^<}$ also extends to a positive continuous function on $\Delta_m$. Let $\til A_{\mathbf n}$ be the coefficient of $\mathbf x^{\mathbf n}$ in $\til F(\mathbf x)$. Then
\(
\widetilde A_{\mathbf n}
=
\frac{\gamma}{\alpha}\frac{\alpha+|\mathbf n|}{\gamma+|\mathbf n|}A_{\mathbf n}
\). Comparing this with (\ref{coffA}), we find that \[
|\alpha| F+\sum_{j=1}^m(1-x_j)\partial_jF=-\frac{\alpha\beta_0}\gamma \til F= \frac{|\alpha|\beta_0}\gamma \til F,
\]
which implies $\ell= \frac{|\alpha|\beta_0}\gamma \frac{\til F}F$. Since both $F|_{\Delta_m^<}$ and $\til F|_{\Delta_m^<}$ extend to positive continuous functions on $\Delta_m$, the same holds for $\ell$. Hence, by \eqref{F(1)},
\[\ell(\mathbf 1)= \frac{|\alpha|\beta_0}\gamma\cdot \frac{\widetilde F(\mathbf1)}{F(\mathbf1)}=\frac{|\alpha|\beta_0}\gamma\cdot\frac{\Gamma(\gamma+1)\Gamma(\beta_0-\alpha)}
{\Gamma(\gamma-\alpha)\Gamma(\beta_0+1)} \cdot\left( \frac{\Gamma(\gamma)\Gamma(\beta_0-\alpha)}
{\Gamma(\gamma-\alpha)\Gamma(\beta_0)}\right)^{-1} =|\alpha|.
\]

Observe that
\[
-\frac{\beta_0(\alpha+|\mathbf n|)}{\gamma+|\mathbf n|}=-\beta_0+\frac{\beta_0(\gamma-\alpha)}{\gamma+|\mathbf n|}.
\]
Thus, by \eqref{coffA} and termwise integration of the absolutely convergent power series for $F(t\mathbf x)$,
\[
\ell(\mathbf x)F(\mathbf x)=-\beta_0 F(\mathbf x)+\beta_0(\gamma-\alpha)\int_0^1 t^{\gamma-1}F(t\mathbf x)\,dt,\quad \mathbf x\in\Delta_m^<.
\]
By continuity, this identity extends to $\Delta_m$. Since $F\asymp1$ on $\Delta_m$, Lemma~\ref{lem:F-holder} now implies that $\ell$ is H\"older continuous on $\Delta_m$ with exponent $1\wedge|\alpha|$.
\end{proof}

\section{Green transform} \label{sec:Green}

\begin{lemma}\label{lem:green-local}
Recall the function $\ell$ from \eqref{eq:ell-multiforce}. Define
\begin{equation}\label{Mt}
M_t=\Big(\frac{D_t}{R_t}\Big)^{|\alpha|} F(\mathbf Q_t),\qquad 0\le t<T_x.
\end{equation}
Then $M$ is a continuous positive local martingale and, in TL time,
\begin{equation}\label{green:eq:MtSDE}
\frac{dM_t}{M_t}=\frac{\ell(\mathbf Q_t)}{R_t}\,\sqrt\kappa\,dB_t.
\end{equation}
Consequently, in CR time,
\begin{equation}\label{green:eq:MsSDE}
\frac{dM_u}{M_u}=\sigma(\mathbf Q_u,J_u)\,d\widehat B_u,
\qquad
\sigma(\mathbf q,j):=\sqrt{\frac\kappa2\frac{1-j}{j}}\,\ell(\mathbf q),
\qquad 0\le u<\zeta^{\CR}.
\end{equation}
\end{lemma}
\begin{proof}
Continuity is immediate, and positivity follows from Lemma~\ref{lem:F} and \eqref{order}. The operator identity \cite[(2.18) and (2.20)]{ZhanReversal}, multiplied by $\kappa/2$, gives
\begin{equation}\label{eq:multiforce-green-PDE}
0=\frac\kappa2\sum_{j,k}(1-x_j)(1-x_k)\partial_j\partial_kF+\sum_j(1-x_j)\left[\frac2{x_j}+4-\kappa+\mathcal R(\mathbf x)\right]\partial_jF-\alpha\mathcal R(\mathbf x)F
\end{equation}
for $0<x_1\le\cdots\le x_m<1$. After localization away from $\{Q^m=1\}$, It\^o's formula applies in integrated form across force-point collisions because the singular drifts are locally integrable and, almost surely, each collision set $\{t\in[0,T_x):W_t=V_t^j\}$, $1\le j\le m$, has Lebesgue measure zero. Writing $\mathcal D=\sum_j(1-x_j)\partial_j$, equations \eqref{dQQ} and \eqref{eq:multiforce-green-PDE} yield
\[
\frac{dF(\mathbf Q_t)}{F(\mathbf Q_t)}=\frac{\sqrt\kappa}{R_t}\sum_j(1-Q_t^j)\frac{\partial_jF(\mathbf Q_t)}{F(\mathbf Q_t)}\,dB_t+\frac{(\kappa-8)\mathcal DF(\mathbf Q_t)/F(\mathbf Q_t)+\alpha\mathcal R(\mathbf Q_t)}{R_t^2}\,dt.
\]
By \eqref{dUpt} and \eqref{dRR},
\[
\frac{dD_t^{-\alpha}}{D_t^{-\alpha}}=\frac{2\alpha}{R_t^2}\,dt,
\qquad
\frac{dR_t^\alpha}{R_t^\alpha}=-\frac{\sqrt\kappa\alpha}{R_t}\,dB_t+\frac{\alpha[-2-\mathcal R(\mathbf Q_t)]}{R_t^2}\,dt.
\]
The quadratic covariation between $R^\alpha$ and $F(\mathbf Q)$ contributes $$-\alpha\kappa\mathcal DF(\mathbf Q_t)F(\mathbf Q_t)^{-1}R_t^{-2}dt=(8-\kappa)\mathcal DF(\mathbf Q_t)F(\mathbf Q_t)^{-1}R_t^{-2}dt.$$ Hence all drift terms cancel, and \eqref{eq:ell-multiforce} gives \eqref{green:eq:MtSDE}. Since $du=2J[R^2(1-J)]^{-1}dt$, the time change \eqref{CR-BM*} gives \eqref{green:eq:MsSDE}.
\end{proof}

Extend the CR-time process $M$ by setting $M_u=0$ on $\{u\ge\zeta^{\CR}\}$. Define
\begin{equation}\label{eq:multiforce-Girsanov-B} \widehat B_u^*:=\widehat B_u-\int_0^u\sigma(\mathbf Q_r,J_r)\,dr,\quad 0\le u<\zeta^\CR. \end{equation}

\begin{lemma}[Green transform]\label{lem:finite-green}
The process $(M_u)_{u\ge0}$ is a nonnegative true martingale with respect to $\F^\CR$. There is a unique probability measure $\PP^*$ on $(\Sigma(w),\F_\infty^0)$ such that
\begin{equation}\label{eq:Pstar-lifetime} \PP^*\{T=T_x\}=1 \end{equation}
and, for every $u\ge0$,
\begin{equation}\label{eq:finite-CR-density} \frac{d\PP^*}{d\PP}\Big|_{\F_u^\CR}=\frac{M_u}{M_0}. \end{equation}
Moreover, $\PP^*$-a.s.\ $\zeta^\CR=\infty$, and $\widehat B^*$ is an $\F^\CR$-Brownian motion under $\PP^*$.
\end{lemma}

\begin{proof}
Fix $0<U<\infty$ and put $c(U)=\Upsilon_0^\alpha e^{|\alpha|U}\max_{\Delta_m}F$. Since $0<J_u\le1$ before $\zeta^\CR$,
\begin{equation}\label{eq:green-CR-bound} M_u=\Upsilon_0^\alpha e^{|\alpha|u}J_u^{|\alpha|}F(\mathbf Q_u)\le c(U),\qquad u\in [0,U]\cap [0,\zeta^\CR) . \end{equation}
The stopping times $\theta_n$ of Lemma~\ref{lem:rho-zeta} satisfy $U\wedge\theta_n<\zeta^\CR$ almost surely. Thus, by Lemma~\ref{lem:green-local} and \eqref{eq:green-CR-bound}, $(M_{u\wedge\theta_n})_{0\le u\le U}$ is a bounded local martingale and hence a true martingale. At $\theta_n\le U$ we have $J_{\theta_n}=n^{-1}$, which gives
\begin{equation}\label{eq:green-CR-rho-bound} M_{\theta_n}\le c(U) n^{-|\alpha|}\qquad\text{on }\{\theta_n\le U\}. \end{equation}
Fix $0\le u\le U$. We claim that $M_{u\wedge\theta_n}\to M_u$ almost surely and in $L^1$. Since $\theta_n\uparrow\zeta^\CR$ almost surely, $M_{u\wedge\theta_n}$ eventually equals $M_u$ on $\{u<\zeta^\CR\}$ and tends to $0=M_u$ on $\{\zeta^\CR\le u\}$ by \eqref{eq:green-CR-rho-bound}. The bound in \eqref{eq:green-CR-bound} implies the $L^1$ convergence, which together with the martingale property of $(M_{u\wedge\theta_n})_{0\le u\le U}$ for each $U>0$ implies that $(M_u)_{u\ge0}$ is a martingale.

Put $\mathcal E_u=M_u/M_0$ and $\sigma_n=t(n)$ for  $n\in\N$. By Section~\ref{sec:canonical}, the $\sigma_n$ are $\F^\TL$-stopping times satisfying
\begin{equation}\label{eq:CR-levels-sup} 0<\sigma_n\le T_x\le T,\qquad \sigma_n\uparrow T_x\quad\text{on }\Sigma(w). \end{equation}
Define $P_n=(K_{\sigma_n})_*(\mathcal E_n\cdot\PP)$ on $(\Sigma(w),\F_\infty^0)$. By Lemma~\ref{lem}, $K_{\sigma_n}$ is measurable with respect to $\F_{\sigma_n}^\TL=\F_n^\CR$. Since $\mathcal E_n\cdot\PP$ gives full measure to $\{n<\zeta^\CR\}$, on which $\sigma_1<\cdots<\sigma_n<T_x$, Lemma~\ref{lem:stopping-time-killing} gives
\begin{equation}\label{eq:green-CR-Pn-support} P_n\{\sigma_1<\cdots<\sigma_n=T\}=1. \end{equation}
For $n<N$, the same lemma gives $K_{\sigma_n}\circ K_{\sigma_N}=K_{\sigma_n}$, so the martingale property of $\mathcal E$ yields
\begin{equation}\label{eq:green-CR-Pn-projective} (K_{\sigma_n})_*P_N=(K_{\sigma_n})_*(\mathcal E_N\cdot\PP)=(K_{\sigma_n})_*(\mathcal E_n\cdot\PP)=P_n. \end{equation}

By \eqref{eq:green-CR-Pn-projective}, the laws $(K_{\sigma_1},\ldots,K_{\sigma_n})_*P_n$ are consistent. Since $\Sigma(w)$ is standard Borel, the Daniell--Kolmogorov extension theorem together with \eqref{eq:green-CR-Pn-support} gives random paths $\Xi_n$ with laws $P_n$ such that, on a common event of probability one,
\begin{equation}\label{eq:green-CR-Xn} \Xi_n=K_{\sigma_n}(\Xi_N),\qquad r_n:=T(\Xi_n)=\sigma_n(\Xi_N)<T(\Xi_N),\qquad n<N. \end{equation}
Restrict the probability space to this event. The paths have a unique common extension $\Xi_\infty\in\Sigma(w)$ of lifetime $\sup_n r_n$. It is measurable since $\{\Xi_\infty\in E_{t,D}\}=\bigcup_n\{\Xi_n\in E_{t,D}\}$ for every generator $E_{t,D}$. For $N>n$, apply Lemma~\ref{lem:stopping-time-killing} to each realization of $\Xi_\infty$ with the constant cutoff $r_N$. Since $\Xi_N=K_{r_N}(\Xi_\infty)$, we obtain $\sigma_n(\Xi_\infty)\wedge r_N=\sigma_n(\Xi_N)=r_n<r_N$.
Hence $\sigma_n(\Xi_\infty)=r_n$ and $K_{\sigma_n}(\Xi_\infty)=\Xi_n$. By \eqref{eq:CR-levels-sup}, $T_x(\Xi_\infty)=T(\Xi_\infty)$. Thus $\PP^*:=\Law(\Xi_\infty)$ satisfies \eqref{eq:Pstar-lifetime}, $(K_{\sigma_n})_*\PP^*=P_n$, and
\begin{equation}\label{eq:green-CR-infinite} \PP^*\{\sigma_n<T_x\text{ for all }n\ge1\}=1,\qquad\text{hence}\qquad \PP^*\{\zeta^\CR=\infty\}=1. \end{equation}

Fix $u\ge0$, $A\in\F_u^\CR$ and an integer $n>u$. Put $\tau=t(u)$. For any $0<a<b$, both $\{\tau\le a\}$ and $A\cap\{\tau\le a\}$ belong to $\F_a^\TL\subset\F_b^0$. Since $f$ and $K_{\sigma_n}(f)$ agree on $[0,b]$ whenever $b<\sigma_n(f)$, we have
\[ \mathbf1_A=\mathbf1_A\circ K_{\sigma_n}\quad\text{on }\{\tau\le a<b<\sigma_n\}. \]
Taking the union over all $0<a<b$, we obtain the same identity on $\{\tau<\sigma_n\}$, which contains $\{n<\zeta^\CR\}$. Since $\{n<\zeta^\CR\}$ has full measure under both $\PP^*$ and $\mathcal E_n\cdot\PP$, we obtain
\[ \PP^*(A)=P_n(A)=\EE[\mathcal E_n\mathbf1_A\circ K_{\sigma_n}]=\EE[\mathcal E_n\mathbf1_A]=\EE[\mathcal E_u\mathbf1_A], \]
where the last equality holds because $\mathcal E$ is a martingale under $\PP$. This proves \eqref{eq:finite-CR-density}.

For uniqueness, \eqref{eq:finite-CR-density} and Lemma~\ref{lem} imply that $(K_{\sigma_n})_*\PP^*=P_n$ for every $n\ge1$. Since $K_{\sigma_n}\circ K_{\sigma_N}=K_{\sigma_n}$ for $n<N$, the measures $P_n$ determine the joint law of $(K_{\sigma_n})_{n\ge1}$ under $\PP^*$. By \eqref{eq:Pstar-lifetime} and \eqref{eq:CR-levels-sup}, the full path is $\PP^*$-a.s.\ the union of these truncations. This proves uniqueness.

Finally, by \eqref{eq:finite-CR-density} and the optional sampling theorem, the density of $\PP^*$ relative to $\PP$ on $\F_{U\wedge\theta_n}^\CR$ is $\mathcal E_{U\wedge\theta_n}$. By \eqref{green:eq:MsSDE}, \eqref{eq:multiforce-Girsanov-B}, and Girsanov's theorem, $(\widehat B^*_{u\wedge\theta_n})_{0\le u\le U}$ is a continuous local martingale under $\PP^*$ with quadratic variation $u\wedge\theta_n$. By \eqref{eq:green-CR-infinite} and the continuity and positivity of $J$, $\theta_n\uparrow\infty$ almost surely under $\PP^*$. L\'evy's characterization now gives the assertion about $\widehat B^*$.
\end{proof}

The preceding lemma immediately gives the CR density identity. For every $u\ge0$ and every nonnegative $\F_u^{\CR}$-measurable $H$, by \eqref{eq:finite-CR-density} and $\PP^*\{\zeta^{\CR}=\infty\}=1$, $\EE[H;u<\zeta^{\CR}] =\EE^*\Big[H\frac{M_0}{M_u}\Big]$. Then we use $M_u=\Upsilon_0^\alpha e^{-\alpha u}J_u^{-\alpha}F(\mathbf Q_u)$ and $M_0=\Upsilon_0^\alpha F(\mathbf q)$ to get
\begin{equation}\label{eq:stopping-density-u*}
\EE[H;u<\zeta^{\CR}]
=e^{\alpha u}F(\mathbf q)\,\EE^*\left[J_u^\alpha F(\mathbf Q_u)^{-1}H\right],\qquad u\ge 0.
\end{equation}

\begin{lemma}\label{lem:negative-moments*}
For every $p\in(0,|\alpha|)$ and $h>0$,
\begin{equation}\label{J-negative-moment*} \sup_{u\ge0}\EE^*\left[\sup_{u\le v\le u+h}J_v^{-p}\right]\lesssim_{p,h}1, \end{equation}
and
\begin{equation}\label{Jhfinite*} \sup_{u\ge0}\EE^*\int_u^{u+h}J_v^{-p-1}\,dv\lesssim_{p,h}1. \end{equation}
\end{lemma}

\begin{proof}
We work under $\PP^*$. Put $Y_u=J_u^{|\alpha|}F(\mathbf Q_u)$. Since $M_u=\Upsilon_0^\alpha e^{-\alpha u}Y_u$, by \eqref{green:eq:MsSDE} and \eqref{eq:multiforce-Girsanov-B},
\[ \frac{dY_u}{Y_u}=\sigma(\mathbf Q_u,J_u)\,d\widehat B_u^*+\bigl[\alpha+\sigma(\mathbf Q_u,J_u)^2\bigr]\,du. \]

Let $r=\sqrt {p|\alpha|}$ and put $V_u=Y_u^{r/\alpha}=J_u^{-r}F(\mathbf Q_u)^{r/\alpha}$ and $a_r=\frac{\kappa r(|\alpha|-r)}{4\alpha^2}>0$.
By It\^o's formula,
\[ \frac{dV_u}{V_u}=\frac r\alpha\sigma(\mathbf Q_u,J_u)\,d\widehat B_u^*+\left[r-a_r\ell(\mathbf Q_u)^2\frac{1-J_u}{J_u}\right]du. \]
Since $F\asymp1$ and $\ell\asymp1$ on $\Delta_m$, we have $V_u\asymp_r J_u^{-r}$, and there are constants $C_r,c_r>0$ such that
\[ \left[r-a_r\ell(\mathbf Q_u)^2\frac{1-J_u}{J_u}\right]V_u\le C_r-c_r(V_u+J_u^{-r-1}). \]
Indeed, for all sufficiently small $J_u$, the LHS is bounded above by $-c_r'J_u^{-r-1}$, while for $J_u$ bounded away from zero the inequality follows by choosing $C_r$ sufficiently large.

Thus, $e^{c_ru}V_u-(C_r/c_r)e^{c_ru}$ is a local supermartingale bounded below on every finite interval, and hence a true supermartingale by conditional Fatou. It follows that
\[ \EE^*[V_u]\le e^{-c_ru}V_0+\frac{C_r}{c_r}(1-e^{-c_ru}),\qquad u\ge0. \]
Since $V_0=F(\mathbf q)^{r/\alpha}\asymp_r1$, we have $\sup_{u\ge0}\EE^*[V_u]\lesssim_r1$. Similarly, $V_u+c_r\int_0^u J_v^{-r-1}\,dv-C_ru$ is a true supermartingale. Hence, for every $h>0$,
\[ c_r\EE^*\int_u^{u+h}J_v^{-r-1}\,dv\le\EE^*[V_u]+C_rh. \]
Since $J_v^{-p-1}\le J_v^{-r-1}$, this proves \eqref{Jhfinite*}.

To prove \eqref{J-negative-moment*}, observe that for each $u\ge0$, $(V_v+C_r(u+h-v))_{u\le v\le u+h}$ is a nonnegative supermartingale. By the maximal inequality for nonnegative supermartingales, for every $\lambda>0$,
\[ \PP^*\left\{\sup_{u\le v\le u+h}V_v\ge\lambda\right\}\le\frac{\EE^*[V_u]+C_rh}{\lambda}\lesssim_{r,h} \lambda^{-1}. \]
Since $p/r<1$, integrating this tail bound gives
$\sup_{u\ge0}\EE^* [\sup_{u\le v\le u+h}V_v^{p/r} ]\lesssim_{p,h} 1$.
Together with $V_v^{p/r}\asymp_p J_v^{-p}$, this proves \eqref{J-negative-moment*}.
\end{proof}

\begin{lemma}\label{lem:q-asymp}
For every $p\in(0,|\alpha|)$,
\BGE \label{eq:q-moment} \EE^*\left[\sup_{v\ge u}\|\mathbf Q_v-\mathbf1\|_\infty^p\right]\lesssim_p e^{-pu},\qquad u\ge0. \EDE
In particular, under $\PP^*$, $\mathbf Q_u\to\mathbf1$ almost surely as $u\to\infty$.
\end{lemma}

\begin{proof}
By \eqref{orderQ} and Lemma~\ref{lem:Z-clock}, for every $v\ge0$, $\|\mathbf Q_v-\mathbf1\|_\infty=1-Q_v^1\le J_v^{-1}e^{-v}$. Thus, by \eqref{J-negative-moment*},
\[ \EE^*\left[\sup_{v\ge u}\|\mathbf Q_v-\mathbf1\|_\infty^p\right]\le\sum_{n=0}^\infty e^{-p(u+n)}\EE^*\left[\sup_{u+n\le v\le u+n+1}J_v^{-p}\right]\lesssim_p e^{-pu}. \]
Since the supremum in \eqref{eq:q-moment} is nonincreasing in $u$, the almost sure convergence follows.
\end{proof}

\begin{lemma}[One-point estimate] \label{lem:uniform-one-point}
For $r>0$, we have the following estimates, where either or both occurrences of $<$ may be replaced by $\le$.
\begin{equation}\label{eq:uniform-one-point}
\PP\{\dist(x,\eta)<r\}
\asymp
\PP\{\crad_{\mathcal U_{T_x}}(x)< r\}
\asymp
\left(1\wedge\frac {r/4}{x-w}\right)^{|\alpha|}.
\end{equation}
\end{lemma}

\begin{proof}
Put $m(u):=\EE^* \Big [J_u^\alpha\frac{F(\mathbf1)}{F(\mathbf Q_u)} \Big]$. Since $F\asymp1$ on $\Delta_m$ and $J_u^\alpha\ge1$, we have $m(u)\gtrsim1$. On the other hand, choosing $p\in(0\vee(|\alpha|-1),|\alpha|)$ and using $J_v^\alpha\le J_v^{-p-1}$, we obtain from \eqref{Jhfinite*} that $\sup_{s\ge0}\int_s^{s+1}m(v)\,dv\lesssim1$.
Taking $H=1$ in \eqref{eq:stopping-density-u*} shows that
$e^{\alpha u}m(u)$ is nonincreasing. Averaging over $[u-1,u]$
therefore gives $m(u)\lesssim1$ for $u\ge1$. Hence $m(u)\asymp1$ for $u\ge 1$.
It follows from \eqref{eq:stopping-density-u*} and $F\asymp1$ that $\PP\{\zeta^{\CR}>u\}\asymp e^{\alpha u}$ for $u\ge 1$. By \eqref{crad=Up}, \eqref{eq:clock-life-CR}, and $\Up_0=x-w$, $\crad_{\mathcal U_{T_x}}(x)=4(x-w)\exp(-\zeta^\CR)$. Thus,
\[
\PP\{\crad_{\mathcal U_{T_x}}(x)< r\}=\PP\left\{\zeta^\CR>-\log\Big(\frac{r/4}{x-w}\Big)\right\}
\asymp
\left( \frac {r/4}{x-w}\right)^{|\alpha|},\qquad \text{if }\frac{r/4}{x-w}\le e^{-1}.
\]
Since the probability is nondecreasing in $r$ and bounded above by $1$, the conformal-radius estimate holds for all $r>0$. The Euclidean-distance estimate follows from \eqref{Koebe}. The estimates with $\le$ follow by applying the corresponding bounds at radii $s>r$ and letting $s\downarrow r$.
\end{proof}

\section{Boundary Green functions} \label{sec:boundary-Green}

We prove Theorems~\ref{thm:cr}--\ref{thm:real} using the Green transform of Section~\ref{sec:Green}. For the conformal radius, we estimate the rate of convergence of the law of $J_u$ to a beta distribution. For Euclidean distance and real intervals, we compare the normalized restarted trace with ordinary SLE.

\subsection{Conformal-radius Green function} \label{sec:CR}

Define $\mathcal C(\mathbf x)=\mathcal R(\mathbf x)+\kappa(\ell(\mathbf x)-\ell(\mathbf1))$, where $\mathcal R$ is as in \eqref{mathcalR}. Then the H\"older continuity of $\ell$ (Lemma~\ref{lem:ell}) gives
\begin{equation}\label{eq:C-near-one} |\mathcal C(\mathbf x)|\lesssim\|\mathbf x-\mathbf1\|_\infty^{1\wedge|\alpha|},\qquad \mathbf x\in\Delta_m,\quad x_1\ge1/2. \end{equation}
Changing \eqref{dJJ} to CR time and using \eqref{eq:multiforce-Girsanov-B} and $\ell(\mathbf1)=|\alpha|$ (Lemma~\ref{lem:ell}), we obtain
\begin{equation}\label{eq:J-CR} dJ_u=\sqrt{\frac\kappa2J_u(1-J_u)}\,d\widehat B_u^*+\left[2-3J_u+\frac12(1-J_u)\mathcal C(\mathbf Q_u)\right]du. \end{equation}

\begin{lemma}\label{lem:jacobi}
Let $p\in(0,|\alpha|)$ and $\lambda_0=(1\wedge p)/4$. Let $\nu$ be the probability measure given by
\begin{equation}\label{nu} \nu(dj)=\ind_{(0,1)}(j)\frac{j^{8/\kappa-1}(1-j)^{4/\kappa-1}}{B(8/\kappa,4/\kappa)}\,\L^1(dj). \end{equation}
For functions on $[0,1]$, we use $\|\cdot\|_\infty$ for the supremum norm on $[0,1]$. For every Lipschitz function $f:[0,1]\to\R$ and every $u\ge0$, writing $\nu(f)=\int_0^1 f(j)\,\nu(dj)$, we have
\begin{equation}\label{eq:jacobi-rate} \left|\EE^*[f(J_u)]-\nu(f)\right|\lesssim_p e^{-\lambda_0u}\operatorname{Lip}(f) \end{equation}
and
\begin{equation}\label{eq:jacobi-weighted-rate} \left|\EE^*\!\left[f(J_u)\frac{F(\mathbf1)}{F(\mathbf Q_u)}\right]-\nu(f)\right|\lesssim_p e^{-\lambda_0u}\bigl(\|f\|_\infty+\operatorname{Lip}(f)\bigr). \end{equation}
In particular, under $\PP^*$, the law of $J_u$ converges weakly to $\nu$ as $u\to\infty$.
\end{lemma}

\begin{proof}
We first prove \eqref{eq:jacobi-rate} for polynomials, with all supremum norms in $j$ taken over $[0,1]$. Define $\phi(j)=\frac\kappa4j(1-j)$ and $\mathscr A=\phi\pa_j^2+(2-3j)\pa_j$, the Jacobi differential operator.
Since $\mathscr A$ preserves the space of polynomials of degree at most $n$ for every $n$, we may define $P_t f=e^{t\mathscr A}f$ on polynomials by the matrix exponential. Writing $w_\nu$ for the density of $\nu$, we have $(\phi w_\nu)'(j)=(2-3j)w_\nu(j)$ for $0<j<1$, and $\phi w_\nu$ vanishes at both endpoints of $[0,1]$. Thus integration by parts gives $\nu(\mathscr A f)=0$, and hence $\nu(P_t f)=\nu(f)$.

Differentiating $\partial_t P_t f=\mathscr A P_t f$ in $j$, we see that $g(t,j):=e^{3t}(P_t f)'(j)$ satisfies
\[ \partial_t g=\phi(j)\partial_j^2g+(\phi'(j)+2-3j)\partial_jg. \]
At a spatial maximum of $g$ or $-g$ on $[0,1]$, the corresponding time derivative is nonpositive, including at the endpoints since $\phi$ vanishes there and the drift points inward. Thus, for all $T,\varepsilon>0$, the maximum of $\pm g(t,j)-\varepsilon t$ on $[0,T]\times[0,1]$ is attained at $t=0$. Letting $\varepsilon\downarrow0$ gives $\|g(t,\cdot)\|_\infty\le\|f'\|_\infty$. Together with $\nu(P_t f)=\nu(f)$, this yields
\begin{equation}\label{eq:jacobi-contraction} \|P_t f-\nu(f)\|_\infty\le\|(P_t f)'\|_\infty\le e^{-3t}\|f'\|_\infty. \end{equation}

Let $u\ge 4\log 2$. Then $e^{-u/4}\le1/2$. Put
\[ \tau=u\wedge\inf\{v\in[u/2,\zeta^\CR):\|\mathbf Q_v-\mathbf1\|_\infty\ge e^{-u/4}\}. \]
By Markov's inequality and \eqref{eq:q-moment},
\[ \PP^*\{\tau<u\}\le e^{pu/4}\EE^*\left[\sup_{v\ge u/2}\|\mathbf Q_v-\mathbf1\|_\infty^p\right]\lesssim_p e^{-pu/4}. \] For $u/2\le v<\tau$, \eqref{eq:C-near-one} gives $|\mathcal C(\mathbf Q_v)|\lesssim e^{-(1\wedge|\alpha|)u/4}$. Applying It\^o's formula to $P_{u-v}f(J_v)$ from $u/2$ to $\tau$ and using \eqref{eq:J-CR}, we obtain
\[ \EE^*\!\left[P_{u-\tau}f(J_\tau)-P_{u/2}f(J_{u/2})\right]=\frac12\EE^*\!\int_{u/2}^\tau(1-J_v)\mathcal C(\mathbf Q_v)(P_{u-v}f)'(J_v)\,dv. \]
Here the stochastic integral in It\^o's formula has mean zero since its integrand is bounded by \eqref{eq:jacobi-contraction}. Formula \eqref{eq:jacobi-contraction} also implies that the absolute value of the RHS is bounded by a constant times
\[ e^{-(1\wedge|\alpha|)u/4}\|f'\|_\infty\int_{u/2}^u e^{-3(u-v)}\,dv\lesssim e^{-(1\wedge|\alpha|)u/4}\|f'\|_\infty. \]
On $\{\tau=u\}$ we have $P_{u-\tau}f(J_\tau)=f(J_u)$, and on $\{\tau<u\}$ the two quantities differ by at most $2\|f'\|_\infty$ by \eqref{eq:jacobi-contraction}. Since \eqref{eq:jacobi-contraction} also gives $\|P_{u/2}f-\nu(f)\|_\infty\le e^{-3u/2}\|f'\|_\infty$, combining the above estimates yields
\[ \left|\EE^*[f(J_u)]-\nu(f)\right|\lesssim_p\left(e^{-3u/2}+e^{-(1\wedge|\alpha|)u/4}+e^{-pu/4}\right)\|f'\|_\infty. \]
Since $p<|\alpha|$, this proves \eqref{eq:jacobi-rate} for polynomials and $u\ge 4\log 2$. For $u<4\log 2$ we use the simple inequality: $\|f-\nu(f)\|_\infty\le\|f'\|_\infty$.

For a Lipschitz function $f$, its Bernstein polynomials converge uniformly to $f$. Their Lipschitz constants are at most $\operatorname{Lip}(f)$ because the derivative of the $n$-th Bernstein polynomial is a convex combination of the slopes $n(f((k+1)/n)-f(k/n))$, $0\le k<n$. This proves \eqref{eq:jacobi-rate} in general.

Finally, since $1\wedge p\le1\wedge|\alpha|$, Lemma~\ref{lem:F-holder}, $F\asymp1$ on $\Delta_m$, and \eqref{eq:q-moment} give
\[ \EE^*\!\left|\frac{F(\mathbf1)}{F(\mathbf Q_u)}-1\right|\lesssim\EE^*\left[\|\mathbf Q_u-\mathbf1\|_\infty^{1\wedge p}\right]\lesssim_p e^{-(1\wedge p)u}. \]
Combining this with \eqref{eq:jacobi-rate} gives \eqref{eq:jacobi-weighted-rate}.
\end{proof}

By \eqref{nu} and \eqref{ckappa0},
\begin{equation}\label{ckappa}
\int_0^1j^\alpha\,\nu(dj)=\frac{\Gamma(12/\kappa)}{\Gamma(8/\kappa)\Gamma(4/\kappa+1)}=c_\kappa^{\rm cr}.
\end{equation}

\begin{lemma}\label{lem:critical}
Let $p$ and $\lambda_0$ be as in Lemma~\ref{lem:jacobi}. Assume in addition that $p>|\alpha|-1$, so that $p+1+\alpha>0$. Put $m(u)=\EE^*[J_u^\alpha\frac{ F(\mathbf1)}{F(\mathbf Q_u)}]$. Then
\begin{equation}\label{eq:critical-rate} |m(u)-c_\kappa^{\rm cr}|\lesssim_p e^{-\chi u},\qquad u\ge0,\qquad \chi :=\frac{\lambda_0(p+1+\alpha)}{p+3-\alpha}>0. \end{equation}
\end{lemma}

\begin{proof}
For $0<\delta\le1$, put $f_\delta(j)=(j\vee\delta)^\alpha$ for $j\in[0,1]$ and $m_\delta(v)=\EE^*[f_\delta(J_v)\frac{F(\mathbf1)}{F(\mathbf Q_v)}]$. Since $\|f_\delta\|_\infty=\delta^\alpha$ and $\operatorname{Lip}(f_\delta)\le|\alpha|\delta^{\alpha-1}$, \eqref{eq:jacobi-weighted-rate} gives $|m_\delta(v)-\nu(f_\delta)|\lesssim_p e^{-\lambda_0v}\delta^{\alpha-1}$, $v\ge0$.

Since $p+1+\alpha>0$, we have
$ 0\le j^\alpha-f_\delta(j)\le \mathbf 1_{\{0< j\le \delta\}} j^\alpha \le\delta^{p+1+\alpha}j^{-p-1}$ for $0<j\le 1$.
Thus, by $F\asymp1$ on $\Delta_m$ and \eqref{Jhfinite*} with $h=2$,
$\sup_{u\ge1}\int_{u-1}^{u+1}|m(v)-m_\delta(v)|\,dv\lesssim_p\delta^{p+1+\alpha}$.
Also, by \eqref{nu}, \eqref{ckappa} and $\alpha=1-8/\kappa$,
$ 0\le c_\kappa^{\rm cr}-\nu(f_\delta)\le\int_0^\delta j^\alpha\,\nu(dj)\lesssim\delta\le\delta^{p+1+\alpha}$,
where the last inequality follows from $p<|\alpha|$. Combining these estimates, we obtain, for $u\ge1$ and $0<h\le1$,
\begin{equation}\label{moving} \int_{u-h}^{u+h}|m(v)-c_\kappa^{\rm cr}|\,dv\lesssim_p\delta^{p+1+\alpha}+h e^{-\lambda_0u}\delta^{\alpha-1}. \end{equation}

By \eqref{eq:stopping-density-u*} with $H=1$, $e^{\alpha u}m(u)=F(\mathbf1)\PP\{u<\zeta^{\CR}\}/F(\mathbf q)$ is nonincreasing. Hence
\[ \frac{|\alpha|}{e^{|\alpha|h}-1}\int_u^{u+h}m(v)\,dv\le m(u)\le\frac{|\alpha|}{1-e^{-|\alpha|h}}\int_{u-h}^u m(v)\,dv. \]
Since both prefactors are $h^{-1}(1+O(h))$ for $0<h\le1$, it follows from \eqref{moving} that
\[ |m(u)-c_\kappa^{\rm cr}|\lesssim_p h+h^{-1}\delta^{p+1+\alpha}+e^{-\lambda_0u}\delta^{\alpha-1}. \]
Taking $\delta=e^{-2\lambda_0u/(p+3-\alpha)}$ and $h=\delta^{(p+1+\alpha)/2}=e^{-\chi u}$ makes all three terms equal to $e^{-\chi u}$. This proves \eqref{eq:critical-rate} for $u\ge1$. For $0\le u\le1$, the monotonicity of $e^{\alpha u} m(u)$ gives $m(u)\le e^{|\alpha|}m(0)\lesssim1$, completing the proof.
\end{proof}

\begin{proof}[Proof of Theorem~\ref{thm:cr}]
Take $p=|\alpha|-\frac12(1\wedge|\alpha|)$. With this choice, $p$ and the exponents $\lambda_0$ and $\chi$ in Lemmas~\ref{lem:jacobi} and~\ref{lem:critical} are $\kappa$-constants.
For $0<\varepsilon<4(x-w)$, set $u=\log(4(x-w)/\varepsilon)$. By \eqref{crad=Up}, \eqref{eq:clock-life-CR}, and $\Upsilon_0=x-w$, we have $\{\crad_{\mathcal U_{T_x}}(x)<\varepsilon\}=\{u<\zeta^{\CR}\}$. By \eqref{eq:stopping-density-u*} with $H=1$ and Lemma~\ref{lem:critical}, we obtain
\[ \PP\{u<\zeta^{\CR}\}=e^{\alpha u}\frac{F(\mathbf q)}{F(\mathbf1)}m(u)=c_\kappa^{\rm cr}\frac{F(\mathbf q)}{F(\mathbf1)}e^{\alpha u}\left[1+O(e^{-\chi u})\right]. \]
Since $e^{-u}=\varepsilon/(4(x-w))$, the result follows.
\end{proof}

\subsection{Euclidean-distance Green function}\label{sec:eucl}
Fix $u\ge0$. On the event $\{u<\zeta^{\CR}\}=\{t(u)<T_x\}$,
recall the convention \eqref{convention-CR}; in particular, $W_u=W_{t(u)}$ and $R_u=X_{t(u)}-W_{t(u)}$. Let $\widetilde\eta^{\,t(u)}$ be the restarted trace at $t(u)$ defined at the beginning of Section~\ref{sec:SLE-processes}.
Define
\[
\widehat\eta^{\,t(u)}(s)
=
\frac{\widetilde\eta^{\,t(u)}(R_u^2s)-W_u}{R_u},
\qquad s\ge0.
\]
We call $\widehat\eta^{\,t(u)}$ the \emph{normalized restarted trace at $t(u)$}. Since half-plane capacity scales quadratically under dilations, the linear time change \(s\mapsto R_u^2s\) ensures that \(\widehat\eta^{\,t(u)}\) is a chordal Loewner trace in its standard capacity parametrization.
Define $\widehat f_{t(u)}(z)=f_{t(u)}(W_u+R_uz)$. Then $\widehat f_{t(u)}(1)=x$ and $\widehat f_{t(u)}'(1)=\frac{R_u}{D_u}=\frac{\Upsilon_u}{J_u}$.
Moreover, \eqref{fut} gives
\BGE \label{fut-normalized} \widehat f_{t(u)}\bigl(\widehat\eta^{\,t(u)}(s)\bigr)=\eta\bigl(t(u)+R_u^2s\bigr),
\qquad s\ge0.\EDE

\begin{lemma}\label{lem:distortion}
There exists a constant  $C>0$  such that the following holds. Fix $u\ge0$ and work on $\{u<\zeta^{\CR}\}=\{t(u)<T_x\}$. For $v\ge 2$, put $\varepsilon=\Upsilon_u e^{-v}$. Then
\BGE \label{Koebe-f}
\widehat f_{t(u)}
\bigl(B(1,J_ue^{-v}(1-Ce^{-v}))\cap\lin\HH\bigr)
\subset
B(x,\varepsilon)\cap\lin\HH
\subset
\widehat f_{t(u)}
\bigl(B(1,J_ue^{-v}(1+Ce^{-v}))\cap\lin\HH\bigr).
\EDE
\end{lemma}
\begin{proof}
By \eqref{Koebe-t}, $B(x,\Upsilon_u)\subset\mathcal U_{t(u)}$. Hence $\widehat g_{t(u)}(z):=\frac{g_{t(u)}(z)-W_u}{R_u}$ is univalent on $B(x,\Upsilon_u)$, sends $x$ to $1$, and has derivative $J_u/\Upsilon_u$ at $x$. The Koebe growth theorem therefore gives
\BGE \label{Koebe-g}
B\left(1,\frac{J_ue^{-v}}{(1+e^{-v})^2}\right)
\subset
\widehat g_{t(u)}\bigl(B(x,\Upsilon_ue^{-v})\bigr)
\subset
B\left(1,\frac{J_ue^{-v}}{(1-e^{-v})^2}\right).
\EDE
Since $f_{t(u)}$ is the continuous extension of $g_{t(u)}^{-1}|_{\HH}$ to $\lin\HH$, $\widehat f_{t(u)}$ is the continuous extension of $\widehat g_{t(u)}^{-1}|_{\HH}$ to $\lin\HH$. Intersecting \eqref{Koebe-g} with \(\lin\HH\), and applying \(\widehat f_{t(u)}\),  we obtain \eqref{Koebe-f} for some suitable \(C\).
\end{proof}

Let $\mathscr L_m=\{\mathbf L\in\R^m:L_m\le\cdots\le L_1\le0\}$. For $\mathbf L\in\mathscr L_m$, let $\PP_{\mathbf L}$ be the law on $(\Sigma(0),\F_\infty^0)$ of the driving function of chordal $\SLE_\kappa(\ulin\rho)$ in $\HH$ from $0$ to $\infty$ with force points $\mathbf L$, interpreting each force point at $0$ as $0^-$. Let $\PP_{\binfty}$ be the corresponding driving-function law for ordinary chordal $\SLE_\kappa$, where $\binfty:=(\infty,\dots,\infty)\in\ha\C^m$. All these laws give full measure to $\{T=\infty\}$. For each $t\ge0$, we use the same $\F_t^0$-measurable version of the trace on $[0,t]$ under all these laws. We extend the values $\eta(s)=\lim_{n\to\infty}g_s^{-1}(W_s+i/n)$ at rational $s\in[0,t]$ by continuity, taking the zero path if $T\le t$ or if this construction fails.

For $\mathbf q\in\Delta_m^<$, put $\mathfrak L(\mathbf q)=(-q_1/(1-q_1),\ldots,-q_m/(1-q_m))\in\mathscr L_m$. By the domain Markov property and affine covariance, on $\{t(u)<T_x\}$ the conditional law of the normalized restarted trace $\widehat\eta^{\,t(u)}$ given $\F_{t(u)}^\TL$ under $\PP$ is the trace law corresponding to $\PP_{\mathfrak L(\mathbf Q_u)}$, since
\[
\frac{V_u^j-W_u}{R_u}
=
-\frac{A_u^j}{R_u}
=
-\frac{Q_u^j}{1-Q_u^j},
\qquad 1\le j\le m.
\]

When evaluating hitting probabilities at random initial configurations and radii that are both measurable at the restarting time, we use the versions obtained from the regular conditional law of the restarted trace under $\PP$. At $t(u)$, these probabilities are $\F_u^\CR$-measurable on $\{u<\zeta^\CR\}$ and are also well defined $\PP^*$-almost surely by Lemma~\ref{lem:finite-green}.

Define $\delta:\mathscr L_m\to(0,\infty]$ by $\delta(\mathbf L)=|L_1|^{-1}$,
where $0^{-1}$ is interpreted as $\infty$. 

\begin{lemma} \label{lem:remote-tv-common}
For any $t>0$ and $\mathbf L\in\mathscr L_m$, $ \TV\! (\PP_{\mathbf L}|_{\F_t^{\TL}},\PP_{\binfty}|_{\F_t^{\TL}} )\lesssim\sqrt t\,\delta(\mathbf L)$.
\end{lemma}

\begin{proof} Let $\delta=\delta(\mathbf L)$.
The assertion is trivial if $\delta=\infty$. Otherwise put $a=|L_1|=\delta^{-1}$. Since both laws give full measure to $\{T=\infty\}$, we work on the space of continuous driving functions on $[0,\infty)$ started from $0$. Let $\tau=\inf\{v\ge0:W_v\le-a/4\}$ and fix $s>t$. Under $\PP_{\binfty}$, the reflection principle and Markov's inequality give
\begin{equation}\label{taulet} \PP_{\binfty}\{\tau\le s\}=\PP_{\binfty}\{|W_s|\ge a/4\}\le\frac4a\EE_{\binfty}|W_s|\lesssim\sqrt s\,\delta. \end{equation}

For $v<\tau$, by \eqref{dWV}, $V_v^j\le V_0^j=L_j\le-a$, so $W_v-V_v^j\ge3a/4$. Up to $\tau$, the drift of $W/\sqrt\kappa$ is therefore $\theta_v=\kappa^{-1/2}\sum_{j=1}^m\rho_j/(W_v-V_v^j)=O(\delta)$ under $\PP_{\mathbf L}$ and zero under $\PP_{\binfty}$. The coefficients of the joint system are Lipschitz on this region, so uniqueness in law holds up to $\tau$. Let $\mathsf P_s$ and $\mathsf Q_s$ be the laws of $(W_{v\wedge\tau}/\sqrt\kappa)_{0\le v\le s}$ under $\PP_{\mathbf L}$ and $\PP_{\binfty}$, respectively. The stopped Girsanov formula and Pinsker's inequality give (see \cite[Proposition~A.2 and the discussion following it]{GenonCatalotLaredo14})
\begin{equation}\label{TV-delta} \TV(\mathsf P_s,\mathsf Q_s)\le\frac12\left(\EE_{\binfty}\int_0^{s\wedge\tau}\theta_v^2\,dv\right)^{1/2}\lesssim\sqrt s\,\delta. \end{equation}

For every $E\in\F_s^0$, we have $E\cap\{\tau>s\}\in\sigma(W_{v\wedge\tau}:0\le v\le s)$. Hence, by \eqref{taulet} and \eqref{TV-delta},
\[ \PP_{\binfty}(E)-\PP_{\mathbf L}(E)\le\TV(\mathsf P_s,\mathsf Q_s)+\PP_{\binfty}\{\tau\le s\}\lesssim\sqrt s\,\delta. \]
Applying the same bound to $E^c$, we obtain $ \TV\!\left(\PP_{\mathbf L}|_{\F_s^0},\PP_{\binfty}|_{\F_s^0}\right)\lesssim\sqrt s\,\delta$.
Since $\F_t^\TL\subset\F_s^0$ for every $s>t$, letting $s\downarrow t$ completes the proof.
\end{proof}

For $r>0$, write $P_\bullet^{\rm E}(r)=\PP_\bullet\{\dist(1,\eta)<r\}$ for $\bullet\in\{\binfty,\mathbf L\}$. For the remainder of this section, put ${\xi_\kappa}=(12/\kappa-1)/2$.

\begin{lemma}\label{lem:remote-eucl}
There exist $\kappa$-constants $\iota,\vartheta_{\rm E},\chi_{\rm E}>0$ such that, for all $\mathbf L\in\mathscr L_m$ and $r>0$,
\begin{equation}\label{eq:remote-eucl-rate}
\left|r^\alpha P_{\mathbf L}^{\rm E}(r)-\chat\right|\lesssim r^\iota+\delta(\mathbf L)^{\chi_{\rm E}},\quad \text{if }r\ge\delta(\mathbf L)^{\vartheta_{\rm E}}.
\end{equation}
\end{lemma}
\begin{proof} Let $\delta=\delta(\mathbf L)$.
Since \eqref{eq:remote-eucl-rate} is trivial for $r\ge1/2$, we may assume that $\delta^{\vartheta_{\rm E}}\le r<1/2$. Set $N_t=(g_t'(1)/(g_t(1)-W_t))^{|\alpha|}$ for $t<T_1$ and $N_t=0$ for $t\ge T_1$. This is the usual boundary Green local martingale under $\PP_{\binfty}$ before $T_1$ (cf.\ \cite[(21)]{Lawler}).

Let $\PP_{\binfty}^*$ be the law on $(\Sigma(0),\F_\infty^0)$ of the driving function of chordal $\SLE_\kappa(\kappa-8)$ started from $(0;1)$ and killed at $T_1$. Under $\PP_{\binfty}$ and $\PP_{\binfty}^*$, the process $Z_s=(g_s(1)-W_s)/\sqrt\kappa$ up to $T_1$ is a Bessel process started from $1/\sqrt\kappa$ with respective drift parameters $a=2/\kappa$ and $a^*=1-6/\kappa$ in the notation of \cite{LawlerBessel}. Let $\nu_t$ and $\nu_t^*$ be the respective subprobability laws of $(Z_s)_{0\le s\le t}$ obtained by restriction to $\{T_1>t\}$. Applying \cite[Proposition~2.2, (7)]{LawlerBessel} with parameters $a$ and $a^*$ and taking the ratio of the two densities relative to Wiener measure, we obtain
\[ \frac{d\nu_t^*}{d\nu_t}(Z)=\left(\frac{Z_t}{Z_0}\right)^\alpha\exp\left(\frac{2\alpha}{\kappa}\int_0^t\frac{ds}{Z_s^2}\right)=N_t, \]
where we used $a^*-a=\alpha$, $a^*+a-1=-4/\kappa$, and $\log g_t'(1)=-(2/\kappa)\int_0^t Z_s^{-2}\,ds$. Integrating and using \cite[Proposition~2.9]{LawlerBessel} with parameter $a^*$ and $1/2-a^*={\xi_\kappa}>0$, we obtain
\begin{equation}\label{eq:remote-mass} \EE_{\binfty}N_t=\PP_{\binfty}^*\{T_1>t\}\lesssim t^{-{\xi_\kappa}},\qquad t>0. \end{equation}
Fix $t>0$ and $h\in(0,1)$, and put $d_t=\dist(1,\eta[0,t])$ and $b=r(1+h)$. Work on $\{d_t\ge b\}$. If $T_1\le t$, then Lemma~\ref{lem:boundary-point-geometry}~(ii) gives $\dist(1,\eta)\ge b$, so both $N_t$ and the conditional probability in \eqref{remote:eq:bufferlocal} vanish. If $t<T_1$, then $g_t$ is conformal on $B(1,b)$ by Lemma~\ref{lem:boundary-point-geometry}~(iii). The Koebe growth and one-quarter theorems give
\[ g_t(B(1,r))\subset B\!\left(g_t(1),\frac{rg_t'(1)}{(1-r/b)^2}\right),\qquad g_t(1)-W_t\ge bg_t'(1)/4. \]
Since $b\asymp r$ and $1-r/b\asymp h$, the domain Markov property at $t$, \eqref{fut}, and Lemma~\ref{lem:uniform-one-point} give, on $\{d_t\ge b\}$,
\begin{equation}\label{remote:eq:bufferlocal} \PP_\bullet\{\dist(1,\eta)<r\mid\F_t^{\TL}\}\lesssim r^{|\alpha|}h^{2\alpha}N_t,\qquad N_t\lesssim r^\alpha,\qquad \bullet\in\{\binfty,\mathbf L\}. \end{equation}
Here, for $\PP_{\binfty}$, we set all force values to be zero in Lemma~\ref{lem:uniform-one-point}. Define
 $E_{\delta,t,h}(r) =h^{2\alpha} [\sqrt t\delta+r^{|\alpha|}t^{-{\xi_\kappa}} ]$.
We claim that, for some constant $C>0$,
\BGE \label{sandwich}
P_{\binfty}^{\rm E}\!\left(\frac r{1+h}\right)-CE_{\delta,t,h}(r)\le P_{\mathbf L}^{\rm E}(r)\le P_{\binfty}^{\rm E}((1+h)r)+CE_{\delta,t,h}(r).
\EDE
For the upper bound, we split according to whether $d_t<b$ and use \eqref{remote:eq:bufferlocal} to obtain
\[ P_{\mathbf L}^{\rm E}(r)\le \PP_{\mathbf L}\{d_t<b\}+Cr^{|\alpha|}h^{2\alpha}\EE_{\mathbf L}\!\left[\ind_{\{d_t\ge b\}}N_t\right]. \]
By Lemma~\ref{lem:remote-tv-common},
\[
\PP_{\mathbf L}\{d_t<b\}\le\PP_{\binfty}\{d_t<b\}+O(\sqrt t \delta)\le P_{\binfty}^{\rm E}(b)+O(\sqrt t \delta).
\]
Moreover, using the bound on $N_t$ in \eqref{remote:eq:bufferlocal}, Lemma~\ref{lem:remote-tv-common} and \eqref{eq:remote-mass} give
\begin{equation}\label{eq:remote-mass-L}\EE_{\mathbf L}\!\left[\ind_{\{d_t\ge b\}}N_t\right]\lesssim\EE_{\binfty}N_t+r^{\alpha}\sqrt t \delta\lesssim t^{-{\xi_\kappa}}+r^{\alpha}\sqrt t \delta.\end{equation}
Since $h^{2\alpha}\ge1$, the term $O(\sqrt t\,\delta)$ is absorbed into $O(E_{\delta,t,h}(r))$, giving the upper bound in \eqref{sandwich}. For the lower bound, use the same argument with $\PP_{\binfty}$ and $\PP_{\mathbf L}$ exchanged, with $r/(1+h)$ in place of $r$ and $r$ in place of $b$, and with \eqref{eq:remote-mass} directly replacing \eqref{eq:remote-mass-L}. This proves \eqref{sandwich}.

We apply \cite[Theorem~1, (9)]{Lawler}, writing $\iota\in(0,1]$ for the exponent denoted there by $\alpha$. The same estimate holds with $<$ in place of $\le$ by applying it at radii $s<r$ and letting $s\uparrow r$. Combining this estimate with \eqref{sandwich}, we get
\begin{equation}\label{eq:remote-error}
\left|r^\alpha P_{\mathbf L}^{\rm E}(r)-\chat\right|\lesssim r^\iota+h+h^{2\alpha}\left[r^\alpha\sqrt t\delta+t^{-{\xi_\kappa}}\right].
\end{equation}

Choose $\kappa$-constants $\chi_{\rm E},\vartheta_{\rm E}>0$ such that $(1+2|\alpha|)\chi_{\rm E}+|\alpha|\vartheta_{\rm E}<1/2$ and $(1+2|\alpha|)\chi_{\rm E}<{\xi_\kappa}$. Taking $t=\delta^{-1}$ and $h=\delta^{\chi_{\rm E}}$, and using $r\ge\delta^{\vartheta_{\rm E}}$, we see that the RHS of \eqref{eq:remote-error} is bounded by a constant times $r^\iota+\delta^{\chi_{\rm E}}+\delta^{1/2-2|\alpha|\chi_{\rm E}-|\alpha|\vartheta_{\rm E}}+\delta^{{\xi_\kappa}-2|\alpha|\chi_{\rm E}}\lesssim r^\iota+\delta^{\chi_{\rm E}}$. This proves \eqref{eq:remote-eucl-rate}.
\end{proof}

\begin{lemma}\label{lem:weighted-transfer}
There exist $\kappa$-constants $\theta_*,c>0$ such that, for all $u\ge0$ and $|\lambda|\le1$,
\begin{equation}\label{transfer:eq:limit} \left|\EE^*\!\left[e^{-\alpha\theta_*u}J_u^\alpha\frac{F(\mathbf1)}{F(\mathbf Q_u)}P_{\mathfrak L(\mathbf Q_u)}^{\rm E}\!\left(J_ue^{-(\theta_*u+\lambda)}\right)\right]-\chat e^{\alpha\lambda}\right|\lesssim e^{-cu}. \end{equation}
\end{lemma}

\begin{proof}
Let $\iota,\vartheta_{\rm E},\chi_{\rm E}>0$ be as in Lemma~\ref{lem:remote-eucl}. Choose $\kappa$-constants $a_*,\theta_*\in(0,1)$ such that $a_*+\theta_*<\vartheta_{\rm E}(1-a_*)$. Let $\Pi_{u,\lambda}$ denote the integrand in \eqref{transfer:eq:limit}. Fix $|\lambda|\le 1$. Since $F\asymp1$ on $\Delta_m$, Lemma~\ref{lem:uniform-one-point} gives $\Pi_{u,\lambda}\lesssim1$ for $u\ge0$. Let $p=|\alpha|/2$. By \eqref{J-negative-moment*}, $\PP^*\{J_u<e^{-a_*u}\}\lesssim e^{-pa_*u}$. Thus, $\EE^*\!\left[\ind_{\{J_u<e^{-a_*u}\}} \left|\Pi_{u,\lambda}-\chat e^{\alpha\lambda}\right|\right]\lesssim e^{-pa_*u}$.

We now work on $\{J_u\ge e^{-a_*u}\}$. Set $r_{u,\lambda}=J_ue^{-(\theta_*u+\lambda)}$. Then $e^{-(a_*+\theta_*)u-1}\le r_{u,\lambda}\le e^{-\theta_*u+1}$ for $u\ge 0$. Let $\delta_u=\delta(\mathfrak L(\mathbf Q_u))$. Lemma~\ref{lem:Z-clock} gives $1-Q_u^1\le e^{-(1-a_*)u}$. Thus, for $u\ge u_0:=\log(2)/(1-a_*)$, $\delta_u \le2e^{-(1-a_*)u}$. Since $a_*+\theta_*<\vartheta_{\rm E}(1-a_*)$, for all sufficiently large $u$, $\delta_u^{\vartheta_{\rm E}}\le r_{u,\lambda}$.
Hence Lemma~\ref{lem:remote-eucl} gives
\[
\left|r_{u,\lambda}^\alpha P_{\mathfrak L(\mathbf Q_u)}^{\rm E}(r_{u,\lambda})-\chat\right|\lesssim r_{u,\lambda}^{\iota}+\delta_u^{\chi_{\rm E}}\lesssim e^{-\iota\theta_*u}+e^{-\chi_{\rm E}(1-a_*)u}.
\]
Moreover, by Lemma~\ref{lem:F-holder} and \eqref{orderQ},
\[
\left|\frac{F(\mathbf1)}{F(\mathbf Q_u)}-1\right|\lesssim(1-Q_u^1)^{1\wedge|\alpha|}\lesssim e^{-(1\wedge|\alpha|)(1-a_*)u}.
\]
Since $\Pi_{u,\lambda}=e^{\alpha\lambda}r_{u,\lambda}^\alpha P_{\mathfrak L(\mathbf Q_u)}^{\rm E}(r_{u,\lambda})F(\mathbf1)/F(\mathbf Q_u)$, combining the estimates on the two events gives \eqref{transfer:eq:limit} for all sufficiently large $u$ with
$ c:=\min\{|\alpha|a_*/2,\iota\theta_*,(1-a_*)\chi_{\rm E},(1-a_*)(1\wedge|\alpha|)\}$.
The uniform bound on $\Pi_{u,\lambda}$ extends the estimate to all $u\ge0$.
\end{proof}

\begin{proof}[Proof of Theorem~\ref{thm:eucl}]
Let $\theta_*,c>0$ be as in Lemma~\ref{lem:weighted-transfer}, and set $\varepsilon_u=(x-w)e^{-(1+\theta_*)u}$ for $u\ge 0$. 

Let $C>0$ be as in Lemma~\ref{lem:distortion}, and set $h_u=2Ce^{-\theta_*u}$. For all sufficiently large $u$, we have $h_u<1$ and $e^{-h_u}\le1-Ce^{-\theta_*u}\le1+Ce^{-\theta_*u}\le e^{h_u}$. Thus, Lemma~\ref{lem:distortion}, with $v=\theta_*u$, gives on $\{u<\zeta^{\CR}\}$
\[ \widehat f_{t(u)}\!\left(B\!\left(1,J_ue^{-(\theta_*u+h_u)}\right)\cap\lin\HH\right)\subset B(x,\varepsilon_u)\cap\lin\HH\subset\widehat f_{t(u)}\!\left(B\!\left(1,J_ue^{-(\theta_*u-h_u)}\right)\cap\lin\HH\right). \]
On the event $\{\dist(x,\eta)<\varepsilon_u\}$, by \eqref{crad=Up} and \eqref{Koebe}, $\Upsilon_{T_x}\le\dist(x,\eta)<\eps_u\le \Upsilon_0e^{-u}$, which implies $u<\zeta^{\CR}$. On the other hand, on $\{u<\zeta^{\CR}\}$, \eqref{Koebe-t} gives $\dist(x,\eta[0,t(u)])\ge\Upsilon_u>\varepsilon_u$. Hence the domain Markov property at $t(u)$ and the conditional law of the normalized restarted trace give
\[ \EE\!\left[P_{\mathfrak L(\mathbf Q_u)}^{\rm E}\!\left(J_ue^{-(\theta_*u+h_u)}\right);u<\zeta^{\CR}\right]\le\PP\{\dist(x,\eta)<\varepsilon_u\} \le\EE\!\left[P_{\mathfrak L(\mathbf Q_u)}^{\rm E}\!\left(J_ue^{-(\theta_*u-h_u)}\right);u<\zeta^{\CR}\right]. \]
By \eqref{eq:stopping-density-u*} and \eqref{transfer:eq:limit}, uniformly for $|\lambda|\le1$,
\[ \EE\!\left[P_{\mathfrak L(\mathbf Q_u)}^{\rm E}\!\left(J_ue^{-(\theta_*u+\lambda)}\right);u<\zeta^{\CR}\right]=\frac{F(\mathbf q)}{F(\mathbf1)}e^{\alpha(1+\theta_*)u}\left[\chat e^{\alpha\lambda}+O(e^{-cu})\right]. \]
Applying this estimate with $\lambda=\pm h_u$, and using $e^{\pm\alpha h_u}=1+O(e^{-\theta_*u})$, we obtain
\[ \PP\{\dist(x,\eta)<\varepsilon_u\}=\chat\frac{F(\mathbf q)}{F(\mathbf1)}e^{\alpha(1+\theta_*)u}\left[1+O(e^{-(c\wedge\theta_*)u})\right]. \]
Since $e^{-u}=(\varepsilon_u/(x-w))^{1/(1+\theta_*)}$ and $u\mapsto\varepsilon_u$ parametrizes all sufficiently small positive scales, the theorem follows with $\chi=(c\wedge\theta_*)/(1+\theta_*)$.
\end{proof}

\subsection{Real-interval Green function}\label{sec:interval}

Throughout this subsection, assume $4<\kappa<8$. Write $P_\bullet^{\mathbb R}(r)=\PP_\bullet\{\eta\cap I(1,r)\ne\varnothing\}$ for $r>0$ and $\bullet\in\{\binfty,\mathbf L\}$.

\begin{lemma}[Ordinary-SLE real-interval constant]\label{lem:ordinary-real}
As $r\downarrow0$,
\[
P_{\binfty}^{\mathbb R}(r)=c_\kappa^{\mathbb R}r^{|\alpha|}[1+O(r^2)],
\qquad
c_\kappa^{\mathbb R}
=
\frac{2^{|\alpha|}\Gamma(4/\kappa)}
{\Gamma(8/\kappa)\Gamma(1-4/\kappa)}.
\]
\end{lemma}
\begin{proof}
For $0<r<1/3$, scaling $I(1,r)$ by $(1-r)^{-1}$ and applying the formula in the proof of \cite[Proposition~4.2]{SchrammZhou} to $[1,1+2r/(1-r)]$ gives
\[
P_{\binfty}^{\mathbb R}(r)=\frac{\Gamma(4/\kappa)}{\Gamma(1-4/\kappa)\Gamma(8/\kappa-1)}\int_{(1-r)/(1+r)}^1 t^{-4/\kappa}(1-t)^{8/\kappa-2}\,dt.
\]
Expanding at $r=0$ gives the stated formula.
\end{proof}

\begin{lemma}\label{lem:remote-real}
Recall that ${\xi_\kappa}=(12/\kappa-1)/2$. Then for all $\mathbf L\in\mathscr L_m$ and $r>0$,
\begin{equation}\label{eq:remote-real-rate}
\left|r^\alpha P_{\mathbf L}^{\mathbb R}(r)-c_\kappa^{\mathbb R}\right|\lesssim r^2+r^\alpha\delta(\mathbf L)^{1/2}+\delta(\mathbf L)^{\xi_\kappa}.
\end{equation}
Consequently, there exist $\kappa$-constants $\vartheta_{\mathbb R},\chi_{\R}>0$ such that
\begin{equation}\label{eq:remote-real-power-rate}
\left|r^\alpha P_{\mathbf L}^{\mathbb R}(r)-c_\kappa^{\mathbb R}\right|\lesssim r^2+\delta(\mathbf L) ^{\chi_{\R}},\quad \text{if }r\ge\delta(\mathbf L)^{\vartheta_{\mathbb R}}.
\end{equation}
\end{lemma}

\begin{proof} Let $\delta=\delta(\mathbf L)$.
By Lemma~\ref{lem:uniform-one-point}, $r^\alpha P_{\mathbf L}^{\mathbb R}(r)\lesssim1$. Thus, if $\delta\vee r\ge1/4$, both \eqref{eq:remote-real-rate} and \eqref{eq:remote-real-power-rate} hold trivially. Assume now $0<\delta,r<1/4$. Choosing $\kappa$-constants $\chi_{\R},\vartheta_{\mathbb R}>0$ such that $\chi_{\R}<{\xi_\kappa}$ and $\chi_{\R}+\vartheta_{\mathbb R}|\alpha|<1/2$, we may obtain \eqref{eq:remote-real-power-rate} from \eqref{eq:remote-real-rate}. Hence it suffices to prove \eqref{eq:remote-real-rate}.

Put $x_-=1-r$, $x_+=1+r$, and $I_r=I(1,r)=[x_-,x_+]$. For $t\ge2$, set $E_t=\{\eta[0,t]\cap I_r\ne\varnothing\}$.
Suppose that $\eta[0,t]\cap I_r=\varnothing$ and that $\eta$ subsequently hits some $z_0\in I_r$. By Lemma~\ref{lem:boundary-point-geometry}~(i) and (ii), $b_t\notin I_r$ and $t<T_{z_0}$. Hence $b_t<z_0\le x_+$, so $b_t<x_-$.

On $\{b_t<x_-\}$, the trace has not hit $I_r$ by time $t$, and by \eqref{fut} it subsequently hits $I_r$ iff the restarted trace $\widetilde\eta^t$ hits $g_t(I_r)=[g_t(x_-),g_t(x_+)]$.

Applying the domain Markov property and Lemma~\ref{lem:uniform-one-point} to the closed disc centered at $g_t(x_+)$ with radius $g_t(x_+)-g_t(x_-)$, we obtain
\BGE \label{PL-Pinfty} 0\le P_\bullet^{\mathbb R}(r)-\PP_\bullet(E_t)=\PP_\bullet\{b_t<x_-,\,\eta[t,\infty)\cap I_r\ne\varnothing\}\lesssim\EE_\bullet\Xi_t,\qquad \bullet\in\{\binfty,\mathbf L\}, \EDE
where
\[ \Xi_t:=\begin{cases}\displaystyle\left(\frac{g_t(x_+)-g_t(x_-)}{g_t(x_+)-W_t}\right)^{|\alpha|},&b_t<x_-,\\[4pt]0,&b_t\ge x_-.\end{cases} \]
We claim that
\BGE \EE_{\binfty}\Xi_t\lesssim r^{|\alpha|}t^{-{\xi_\kappa}},\qquad \EE_{\mathbf L}\Xi_t\lesssim r^{|\alpha|}t^{-{\xi_\kappa}}+\sqrt t\delta.\label{E*Et} \EDE
By Loewner's equation, $g_t'(z)=\exp(-\int_0^t 2(g_s(z)-W_s)^{-2}\,ds)$ for $z>b_t$, which is increasing in $z$ since $g_s(z)-W_s$ is positive and increasing in $z$ on $(b_t,\infty)$ for every $s\le t$. Thus, on $\{b_t<x_-\}$, we have $g_t(x_+)-g_t(x_-)\le 2r\,g_t'(x_+)$. It follows that $0\le\Xi_t\le1\wedge\Big(\frac{2r\,g_t'(x_+)}{g_t(x_+)-W_t}\Big)^{|\alpha|}$ on $\{t<T_{x_+}\}$, while $\Xi_t=0$ on $\{T_{x_+}\le t\}$.
By scaling and \eqref{eq:remote-mass}, we get the first inequality in \eqref{E*Et}, where the power of $x_+$ is absorbed into the implicit constant since $1<x_+<5/4$.
Since $0\le\Xi_t\le1$, Lemma~\ref{lem:remote-tv-common} gives the second inequality in \eqref{E*Et}.

Lemma~\ref{lem:remote-tv-common} implies that $ |\PP_{\mathbf L}(E_t)-\PP_{\binfty}(E_t) |\lesssim\sqrt t \delta$, which together with \eqref{PL-Pinfty} and \eqref{E*Et} implies
$|P_{\mathbf L}^{\mathbb R}(r)-P_{\binfty}^{\mathbb R}(r) |\lesssim r^{|\alpha|}t^{-{\xi_\kappa}}+\sqrt t\delta$.
Taking $t=\delta^{-1}$, we get $|r^\alpha P_{\mathbf L}^{\mathbb R}(r)-r^\alpha P_{\binfty}^{\mathbb R}(r)|\lesssim r^\alpha\delta^{1/2}+\delta^{{\xi_\kappa}}$.
Combining this with Lemma~\ref{lem:ordinary-real} yields \eqref{eq:remote-real-rate}.
\end{proof}

\begin{proof}[Proof of Theorem~\ref{thm:real}]
By Lemma~\ref{lem:uniform-one-point} applied to closed discs, we have $r^\alpha P_{\mathfrak L(\mathbf q)}^{\mathbb R}(r)\lesssim1$ for $\mathbf q\in\Delta_m^<$ and $r>0$.
The proof of Lemma~\ref{lem:weighted-transfer} therefore applies with $P_{\mathfrak L(\mathbf q)}^{\rm E}$, $\chat$, $\iota$, $\vartheta_{\rm E}$, and $\chi_{\rm E}$ replaced by $P_{\mathfrak L(\mathbf q)}^{\mathbb R}$, $c_\kappa^{\mathbb R}$, $2$, $\vartheta_{\mathbb R}$, and $\chi_{\mathbb R}$, respectively, using Lemma~\ref{lem:remote-real} in place of Lemma~\ref{lem:remote-eucl}. Thus, there exist $\kappa$-constants $\theta_*,c>0$ such that, for all $u\ge0$ and $|\lambda|\le1$,
\begin{equation}\label{transfer:eq:real-limit} \left|\EE^*\!\left[e^{-\alpha\theta_*u}J_u^\alpha\frac{F(\mathbf1)}{F(\mathbf Q_u)}P_{\mathfrak L(\mathbf Q_u)}^{\mathbb R}\!\left(J_ue^{-(\theta_*u+\lambda)}\right)\right]-c_\kappa^{\mathbb R}e^{\alpha\lambda}\right|\lesssim e^{-cu}. \end{equation}
As in the proof of Theorem~\ref{thm:eucl}, put $\varepsilon_u=(x-w)e^{-(1+\theta_*)u}$. For $u>0$, a hit of $I(x,\varepsilon_u)$ implies $\Upsilon_{T_x}\le\dist(x,\eta)\le\varepsilon_u<\Upsilon_0e^{-u}$ by \eqref{crad=Up} and \eqref{Koebe}, so $u<\zeta^\CR$. For all sufficiently large $u$, take $v=\theta_*u\ge2$ in \eqref{Koebe-g}. The required inclusions for closed intervals follow by taking closures and intersecting with $\R$, since $\widehat g_{t(u)}$ is univalent and symmetric about $\R$ on a neighborhood of $\lin{B(x,\varepsilon_u)}$ on $\{u<\zeta^\CR\}$. The rest of the proof follows that of Theorem~\ref{thm:eucl}, using \eqref{transfer:eq:real-limit} in place of \eqref{transfer:eq:limit}.
\end{proof}

\section{Boundary Minkowski content}\label{sec:boundary-minkowski}

Throughout this section, we assume $4<\kappa<8$ and retain the standing assumptions on the force points and weights. We adopt the notation and terminology introduced in and immediately before Theorem~\ref{thm:boundary-minkowski-intro}, write $d=d_\partial$, and use $x$ and $y$ for points of $(w,\infty)$.

Following the general strategy of \cite[Sections~5 and~6]{Zhan}, we derive an $L^2$ rate of convergence for the Minkowski content approximations from a quantitative two-point Green function estimate for real intervals. The proof of the stability estimate \eqref{eq:real-green-stability} requires a modification of the argument in \cite[Lemma~4.13]{Zhan}, since the image of the separating crosscut need not enclose all the force points. We control the displacements of the force points using the modified Loewner map and then apply the H\"older continuity of $F$.

We work with the usual augmentation of $\F^\TL$ under $\PP$, retaining the same notation. The domain Markov property continues to hold since every stopping time for the augmented filtration agrees almost surely with a stopping time for the original right-continuous filtration.

Both the original trace and any trace restarted at a stopping time are almost surely continuous and adapted to their respective filtrations. Thus the first hitting time of any nonempty random closed set measurable at the starting time of the trace is a stopping time for the corresponding filtration.

Since $\eta$ is continuous and tends to infinity, its range is closed. For every nonempty compact interval $J\subset[w,\infty)$, $\{S_\pa\cap J\ne\varnothing\}=\left\{\inf_{q\in\Q_{\ge0}}\dist(\eta(q),J)=0\right\}$.
Thus $S_\pa$ is a random closed set. Since $w\in S_\pa$, the distance $\dist(x,S_\pa)$ is finite, continuous in $x$, and measurable for each fixed $x$, hence jointly measurable. Define the random locally finite measures
\[ \mu_r=r^\alpha\L^1|_{S_\pa^r\cap[w,\infty)},\qquad r>0. \]

\subsection{Two-point upper bound}\label{sec:two-point-upper}

For $z>w$ and $r>0$, put $\tau_r(z)=\inf\{s\ge0:|\eta(s)-z|\le r\}$ and, for $0\le t<T_z$, define
\[\mathbf q_t(z)=(q_t^1(z),\ldots,q_t^m(z)),\qquad q_t^j(z)=\frac{W_t-V_t^j}{g_t(z)-V_t^j},\quad 1\le j\le m,\] and
\begin{equation}\label{eq:real-green-observable} \mathcal G_t(z):=c_\kappa^{\mathbb R}\cdot\frac{F(\mathbf q_t(z))}{F(\mathbf1)}\cdot\left(\frac{g_t'(z)}{g_t(z)-W_t}\right)^{|\alpha|}. \end{equation}
We set $\mathcal G_t(z)=0$ for $T_z\le t\le \infty$.

Let $\chi$ be as in Theorem~\ref{thm:real}. By replacing it with $\chi\wedge 1$, we assume that $\chi\le 1$.

\begin{lemma}\label{lem:boundary-scale-descent}
Let $z>w$, $0<r<R<z-w$, and let $\tau$ be an $\F^{\TL}$-stopping time. On $\{\tau<\tau_R(z)\}$,
\begin{equation}\label{eq:real-green-observable-upper} \mathcal G_\tau(z)\lesssim R^\alpha, \end{equation}
\begin{equation}\label{eq:boundary-scale-descent} \PP\{\tau_r(z)<\infty\mid\F_\tau^{\TL}\}\lesssim\left(\frac rR\right)^{|\alpha|}, \end{equation}
and
\begin{equation}\label{eq:conditional-real-rate} \left|r^\alpha\PP\{\eta[\tau,\infty)\cap I(z,r)\ne\varnothing\mid\F_\tau^{\TL}\}-\mathcal G_\tau(z)\right|\lesssim R^\alpha\left(\frac rR\right)^\chi. \end{equation}
\end{lemma}

\begin{proof}
Throughout the proof we work on $\{\tau<\tau_R(z)\}$. If $T_z\le\tau$, then $\mathcal G_\tau(z)=0$, and both conditional probabilities vanish by Lemma~\ref{lem:boundary-point-geometry}~(ii). We may therefore assume that $\tau<T_z$. By Lemma~\ref{lem:boundary-point-geometry}~(iii), $g_\tau$ is conformal on $B(z,R)$. Koebe's one-quarter theorem gives $g_\tau(z)-W_\tau\ge g_\tau(z)-O_\tau\ge g_\tau'(z)R/4$.
Since $F\asymp1$ on $\Delta_m$, this proves \eqref{eq:real-green-observable-upper}. If $r/R$ is bounded below by a fixed positive constant, the other two estimates now follow from the trivial probability bound. It thus suffices to consider sufficiently small $r/R$.

Put $\widehat g_\tau=(g_\tau-W_\tau)/(g_\tau(z)-W_\tau)$ and $a=rg_\tau'(z)/(g_\tau(z)-W_\tau)$. Then $a\le4r/R$. Since $r<R$, the Koebe growth theorem and continuity give $\lin{B(1,a_-)}\subset\widehat g_\tau(\lin{B(z,r)})\subset\lin{B(1,a_+)}$, where $a_\pm=a/(1\mp r/R)^2$. Thus the domain Markov property at $\tau$, \eqref{fut}, and Lemma~\ref{lem:uniform-one-point} give $\PP\{\tau_r(z)<\infty\mid\F_\tau^{\TL}\}\lesssim a_+^{|\alpha|}\lesssim(r/R)^{|\alpha|}$, proving \eqref{eq:boundary-scale-descent}.

Intersecting the inclusions with $\R$ gives $I(1,a_-)\subset\widehat g_\tau(I(z,r))\subset I(1,a_+)$. Hence, by the domain Markov property at $\tau$ and \eqref{fut}, $P_{\mathfrak L(\mathbf q_\tau(z))}^{\mathbb R}(a_-)\le\PP\{\eta[\tau,\infty)\cap I(z,r)\ne\varnothing\mid\F_\tau^{\TL}\}\le P_{\mathfrak L(\mathbf q_\tau(z))}^{\mathbb R}(a_+)$.
Since $a_\pm=a(1+O(r/R))$, $a\lesssim r/R$, and $\chi\le1$, Theorem~\ref{thm:real} gives
\[ r^\alpha P_{\mathfrak L(\mathbf q_\tau(z))}^{\mathbb R}(a_\pm)=\mathcal G_\tau(z)\left[1+O\left(\left(\frac rR\right)^\chi\right)\right]. \]
Combining these estimates with \eqref{eq:real-green-observable-upper} proves \eqref{eq:conditional-real-rate}.
\end{proof}

Following \cite[Section~2]{Zhan}, we write $d_\Omega(E,F)$ for the extremal distance between $E$ and $F$ in $\Omega$, and $\operatorname{rad}_z(E)=\sup\{|z-z'|:z'\in E\cup\{z\}\}$. In the remainder of this section, whenever $w<x<y$, we write $M=x-w$ and $L=y-x$. Thus, $y-w=L+M$.

\begin{lemma} \label{lem:boundary-return}
Let $w<x<y$,  $0<r,R<L/10$, and put $\sigma=\tau_R(y)$. Then
\begin{equation}\label{boundary-return-conditional}
\PP\{\tau_r(x)<\infty\mid\F_\sigma^{\TL}\}\lesssim\left(\frac{rR}{L^2}\right)^{|\alpha|},\qquad\text{on }\{\sigma<\tau_r(x)\}.
\end{equation}
Consequently,
\begin{equation}\label{boundary-return-joint}
\PP\{\tau_R(y)<\tau_r(x)<\infty\}\lesssim\left(\frac{R}{L+M}\right)^{|\alpha|} \left(\frac{rR}{L^2}\right)^{|\alpha|}\lesssim \left(\frac rL\right)^{|\alpha|}\left(\frac RL\right)^{2|\alpha|}.
\end{equation}
\end{lemma}
\begin{proof}
Write $E=\{\sigma<\tau_r(x)\}$. By Lemma~\ref{lem:boundary-point-geometry}~(ii), on $E\cap\{x\in\overline K_\sigma\}$ the conditional probability in \eqref{boundary-return-conditional} is zero. It remains to work on $A:=E\cap\{x\notin\overline K_\sigma\}\in\F_\sigma^{\TL}$.
Put $H=H_\sigma$, $g=g_\sigma$, $W=W_\sigma$, $O=O_\sigma$, and $X=g(x)$.

On $A$, $\dist(x,\eta[0,\sigma])>r$. By Lemma~\ref{lem:boundary-point-geometry}~(iii), $x>b_\sigma$ and $g$ is conformal in a neighborhood of $\lin{B(x,r)}$. By Lemma~\ref{lem:boundary-point-geometry}~(i), $b_\sigma<x-r$. Hence, using $O=g(b_\sigma^+)$ and the monotonicity of $g$ on $(b_\sigma,\infty)$,
\begin{equation}\label{boundary-return-real-order} W\le O<g(x-r)<X<g(x+r)<g(y-R). \end{equation}

By definition of $\sigma$, $\eta(\sigma)$ belongs to $\pa B(y,R)$ and is not in $\eta[0,\sigma)$. Since $b_\sigma<x-r<y-R$, we have ${\eta(\sigma)}\in\HH$. Let $\lambda$ be the open line segment joining ${\eta(\sigma)}$ to $y-R$. Since $\lambda\subset B(y,R)\cap\HH$, it is disjoint from $\eta[0,\sigma]$. Moreover, since $y-R>b_\sigma$, the part of $\lambda$ sufficiently close to $y-R$ lies in $H$. By connectedness, $\lambda\subset H$. By Lemma~\ref{lem:boundary-point-geometry}~(iv), $g(z)\to W$ as $z\to{\eta(\sigma)}$ along $\lambda$. Hence $g(\lambda)$ is a crosscut of $\HH$ joining $W$ to $g(y-R)$.

Put $\widetilde B=g(\lin{B(x,r)}\cap\lin\HH)$. Since $f_\sigma(\widetilde B)=\lin{B(x,r)}\cap\lin\HH$ and $f_\sigma(\lin{g(\lambda)})=\lin\lambda$ are disjoint, $\widetilde B$ is disjoint from $\lin{g(\lambda)}$. Moreover, $\widetilde B$ is connected and, by \eqref{boundary-return-real-order}, contains $X\in(W,g(y-R))$. Hence $\widetilde B$ lies in the closure of the bounded component of $\HH\sem g(\lambda)$. Thus every curve in $\HH$ joining $\widetilde B$ to $(-\infty,W]$ must meet $\lin{g(\lambda)}$. Applying $f_\sigma$ to the initial portion of such a curve up to its first intersection with $\lin{g(\lambda)}$, we obtain a curve joining $\lin{B(x,r)}\cap\lin\HH$ to $\lin\lambda$, with interior in $H$. This curve crosses both half-annuli
\[ A_x=\{z\in\HH:r<|z-x|<L/3\},\qquad A_y=\{z\in\HH:R<|z-y|<L/3\}. \]
Indeed, $\lin\lambda\subset\lin{B(y,R)}$, so every point of $\lin\lambda$ is at distance at least $L-R>L/3$ from $x$, whereas every point of $\lin{B(x,r)}$ is at distance at least $L-r>L/3$ from $y$. Since $A_x$ and $A_y$ are disjoint, conformal invariance, the comparison principle, and the series inequality for extremal length give
\begin{equation}\label{boundary-return-extremal} d_{\HH}\bigl(\widetilde B,(-\infty,W]\bigr)\ge\frac1\pi\log\frac{L}{3r}+\frac1\pi\log\frac{L}{3R}=\frac1\pi\log\frac{L^2}{9rR}. \end{equation}

Put $q =\sup\{|z-X|:z\in\widetilde B\}$.
The set $\widetilde B$ is compact and connected, intersects $\mathbb R$, and is disjoint from $(-\infty,W]$. Hence \cite[Proposition~2.4]{Zhan} and \eqref{boundary-return-extremal} give
\begin{equation}\label{boundary-return-image-radius}
1\wedge\frac q{X-W}
\lesssim
\exp\!\left\{-\pi d_{\mathbb H}\bigl(\widetilde B,(-\infty,W]\bigr)\right\}
\lesssim
\frac{rR}{L^2}.
\end{equation}

On $A\cap\{\tau_r(x)<\infty\}$, by \eqref{fut} and the boundary correspondence on $(b_\sigma,\infty)$, the restarted trace $\widetilde\eta^\sigma$ visits $\widetilde B$ and hence intersects $\lin{B(X,q)}$. The domain Markov property at $\sigma$, Lemma~\ref{lem:uniform-one-point}, and \eqref{boundary-return-image-radius} therefore give, on $A$,
\[
\PP\{\tau_r(x)<\infty\mid\F_\sigma^{\TL}\}
\lesssim
\left(1\wedge\frac q{X-W}\right)^{|\alpha|}
\lesssim
\left(\frac{rR}{L^2}\right)^{|\alpha|}.
\]
Together with the zero conditional probability on $E\setminus A$, this proves \eqref{boundary-return-conditional}.

Finally, Lemma~\ref{lem:uniform-one-point} at $y$ gives $\PP\{\sigma<\infty\}
\lesssim \Big(\frac{R}{L+M}\Big)^{|\alpha|}$.
Since $E\in\F_\sigma^{\TL}$, the tower property gives the first inequality in \eqref{boundary-return-joint}, while the second is obvious.
\end{proof}

\begin{proposition} [Two-point estimate] \label{prop:boundary-two-point-upper}
For $w<x<y$ and $r_1,r_2>0$,
\begin{equation}\label{eq:boundary-two-point-upper}
\PP\{\tau_{r_1}(x)<\infty,\,\tau_{r_2}(y)<\infty\}\lesssim \left(1\wedge\frac{r_1}{M}\right)^{|\alpha|}\left(1\wedge \frac{r_2}{L}\right)^{|\alpha|}.
\end{equation}
\end{proposition}

\begin{proof}
The proof follows the argument of \cite[Lemma~2.3]{Lawler}.
If $r_2\ge L/20$, then $1\wedge r_2/L\ge 1/20$, and the one-point estimate at $x$ proves \eqref{eq:boundary-two-point-upper}. Hence suppose $r_2<L/20$. If $r_1\ge M/2$, then $1\wedge r_1/M\ge1/2$, and the one-point estimate at $y$, together with $y-w>L$, proves \eqref{eq:boundary-two-point-upper}. Hence suppose $r_1<M/2$ so that the RHS of \eqref{eq:boundary-two-point-upper} becomes $(\frac{r_1r_2}{ML})^{|\alpha|}$. If $r_1\ge L/20$, then the one-point estimate at $y$, together with $y-w>M$, again proves \eqref{eq:boundary-two-point-upper}. Hence suppose $r_1<L/20$. Write $\tau_x=\tau_{r_1}(x)$ and $\tau_y=\tau_{r_2}(y)$. Since $r_1+r_2<L$, the two closed target half-discs are disjoint, and continuity of the trace implies that $\tau_x\ne\tau_y$ whenever both are finite. Thus, on the event in \eqref{eq:boundary-two-point-upper}, either $\tau_y<\tau_x$ or $\tau_x<\tau_y$.

Lemma~\ref{lem:boundary-return}, with $R=r_2$ and $r=r_1$, gives $\PP\{\tau_y<\tau_x<\infty\}\le C(r_2/(L+M))^{|\alpha|}(r_1r_2/L^2)^{|\alpha|}$. Since $r_2<L$, this proves the desired bound in \eqref{eq:boundary-two-point-upper} for this case.

It remains to consider $\tau_x<\tau_y$. Put $R_0=L/20$ and $R_n=2^{-n}R_0$, and define $E_{-1}=\{\tau_x<\tau_{R_0}(y)\}$ and $E_n=\{\tau_{R_n}(y)<\tau_x<\tau_{R_{n+1}}(y)\}$ for $n\ge0$. On $\{\tau_x<\infty\}$, we have $|\eta(\tau_x)-y|\ge L-r_1>R_0$, so none of the stopping times $\tau_{R_n}(y)$ can equal $\tau_x$. 
Hence
\[ \{\tau_x<\tau_y<\infty\}\subset(E_{-1}\cap\{\tau_y<\infty\}) \cup\bigcup_{n\in\N_0:\,R_n>r_2}(E_n\cap\{\tau_y<\infty\}). \]

The event $E_{-1}$ is $\mathcal F_{\tau_x}^{\TL}$-measurable. On $E_{-1}$, Lemma~\ref{lem:boundary-scale-descent}, conditionally at $\tau_x$, gives $\PP\{\tau_y<\infty\mid\mathcal F_{\tau_x}^{\TL}\}\le C(r_2/R_0)^{|\alpha|}$. Therefore, by the one-point estimate at $x$,
\[
\PP\{E_{-1},\tau_y<\infty\}
\lesssim
\left(\frac{r_2}{R_0}\right)^{|\alpha|}
\PP\{\tau_x<\infty\}
\lesssim
\left(\frac{r_1}{M}\right)^{|\alpha|}
\left(\frac{r_2}{L}\right)^{|\alpha|}.
\]

Fix $n\ge0$. The event $E_n$ is
$\mathcal F_{\tau_x}^{\TL}$-measurable. On $E_n$,
\(
\PP\{\tau_y<\infty\mid\mathcal F_{\tau_x}^{\TL}\}
\lesssim
 (1\wedge \frac{r_2}{R_{n+1}} )^{|\alpha|}
\),
where Lemma~\ref{lem:boundary-scale-descent} is used when
$R_{n+1}>r_2$, while the other case is trivial. On the other hand,
Lemma~\ref{lem:boundary-return} gives $\PP(E_n)
\lesssim
\left(\frac{R_n}{L+M}\right)^{|\alpha|}
\left(\frac{r_1R_n}{L^2}\right)^{|\alpha|}$.
Combining the two estimates and using $R_{n+1}=R_n/2$, we obtain
\[ \PP\{E_n,\tau_y<\infty\}\lesssim\left(\frac{r_1r_2R_n}{(L+M)L^2}\right)^{|\alpha|} \asymp \left(\frac{r_1r_22^{-n}}{(L+M)L }\right)^{|\alpha|}. \]
Summing over $n\ge0$ gives the desired bound in \eqref{eq:boundary-two-point-upper}.
\end{proof}

\subsection{Two-point Green function for real intervals}\label{sec:two-point-green}
For $x\ge w$ and $r>0$, put $\sigma_r(x)=\inf\{t\ge0:\eta(t)\in I(x,r)\}$. Since $w\in S_\pa$ and $S_\pa$ is closed, we have $\{\sigma_r(x)<\infty\}=\{\dist(x,S_\pa)\le r\}=\{x\in S_\pa^r\}$.

\begin{lemma} \label{lem:boundary-excursion-real}
Let $w<x<y$, and suppose $0<r_1<R_1<S_1<(L\wedge M)/20$ and $0<r_2<R_2<L/20$. Put $\tau_1=\tau_{R_1}(x)$, $\tau_2=\tau_{R_2}(y)$, $\sigma_1=\sigma_{r_1}(x)$, and $\sigma_2=\sigma_{r_2}(y)$. On $\{\tau_1<T_x\}$, let $\Lambda$ be the component of $\partial B(x,S_1)\cap H_{\tau_1}$ having $x+S_1$ as an endpoint, and put
\[ \xi:=\inf\left\{t>\tau_1:\dist\bigl(g_{\tau_1}(\eta[\tau_1,t]\cap H_{\tau_1}),g_{\tau_1}(\Lambda)\bigr)=0\right\}. \]
On $\{\tau_1\ge T_x\}$ put $\xi=\infty$.
Then
\begin{equation}\label{eq:boundary-excursion-one} \PP\{\xi<\sigma_1<\infty\}\lesssim\left(\frac{r_1}{M}\right)^{|\alpha|}\left(\frac{R_1}{S_1}\right)^{|\alpha|}, \end{equation}
\begin{equation}\label{eq:boundary-excursion-two} \PP\{\tau_1<\tau_2,\,\xi<\sigma_1<\sigma_2<\infty\} \lesssim\left(\frac{r_1}{M}\right)^{|\alpha|}\left(\frac{r_2}{R_2}\right)^{|\alpha|} \left(\frac{R_1}{S_1}\right)^{|\alpha|}, \end{equation}
and
\begin{equation}\label{eq:boundary-excursion-order} \PP\{\tau_2<\tau_1<\sigma_1<\sigma_2<\infty\}\lesssim\left(\frac{r_1}{M}\right)^{|\alpha|} \left(\frac{r_2}{L}\right)^{|\alpha|}\left(\frac{R_2}{L}\right)^{|\alpha|}. \end{equation}
\end{lemma}

\begin{proof}
By Lemma~\ref{lem:boundary-point-geometry}~(i), $b_t<x-r_1$ if $t<\sigma_1\wedge T_x$, whereas $b_t>x+r_1$ if $T_x\le t<\sigma_1$. In the latter case, every point of $I(x,r_1)$ has been swallowed without being hit, so $\sigma_1=\infty$ by part~(ii) of the same lemma. In particular, if $\sigma_1<\infty$, then $\sigma_1\le T_x$ and $\sigma_1<\sigma_2$, since a visit to $I(y,r_2)$ before $\sigma_1$ would imply $T_x\le\sigma_2<\sigma_1$. We also have $T_x\le T_y$.

Work on $\{\tau_1<T_x\}$, and write $z_\theta=x+S_1e^{i\theta}$. Since $\eta[0,\tau_1]$ joins $w$ to a point of $\pa B(x,R_1)$ and $x+S_1>b_{\tau_1}$, the minimum $\theta_*:=\min\{\theta\in[0,\pi]:z_\theta\in\eta[0,\tau_1]\}$ exists and is strictly positive. By connectedness, $\Lambda=\{z_\theta:0<\theta<\theta_*\}\subset H_{\tau_1}$.  Since $\Lambda$ is bounded and $f_{\tau_1}(z)=z+o(1)$ as $z\to\infty$, $g_{\tau_1}(\Lambda)$ is bounded. Let $Z$ be the set of subsequential limits of $g_{\tau_1}(z_\theta)$ as $\theta\uparrow \theta_*$. Since $g_{\tau_1}$ is a homeomorphism from $H_{\tau_1}$ onto $\HH$, and $z_{\theta_*}\notin H_{\tau_1}$, $Z$ is a subset of $\R$. Writing $Z$ as the intersection of the closures of $\{g_{\tau_1}(z_\theta):\theta_*-\eps\le \theta<\theta_*\}$ over all $\eps\in (0,\theta_*)$, we see that $Z$ is compact and connected. By the continuity of $f_{\tau_1}$ on $\lin\HH$, $f_{\tau_1}(Z)=\{z_{\theta_*}\}$. If $Z$ contained more than one point, then $f_{\tau_1}$ would be constant on a nondegenerate real interval, contradicting the Schwarz reflection principle and the identity theorem. Denote the unique point in $Z$ by $p_-$, and put $p_+=g_{\tau_1}(x+S_1)$. Since $f_{\tau_1}(p_-)=z_{\theta_*}\in\eta[0,{\tau_1}]$ and $b_{\tau_1}<x<x+S_1$, the boundary correspondence between $(b_{\tau_1},\infty)$ and $(O_{\tau_1},\infty)$ gives $p_-\le O_{\tau_1}<g_{\tau_1}(x)<p_+$. Consequently, $\Gamma:=\lin{g_{\tau_1}(\Lambda)}$ is a closed crosscut with endpoints $p_-$ and $p_+$.

Since $\dist(x,\eta[0,{\tau_1}])=R_1$ and ${\tau_1}<T_x$, Lemma~\ref{lem:boundary-point-geometry}~(iii) gives $B(x,R_1)\cap\HH\subset H_{\tau_1}$. We may choose a simple arc joining $\eta({\tau_1})$ to $x$ with interior in $B(x,R_1)\cap\HH$. Its image under $g_{\tau_1}$, by Lemma~\ref{lem:boundary-point-geometry}~(iv), joins $W_{\tau_1}$ to $g_{\tau_1}(x)$ and is disjoint from $\Gamma$. Since $g_{\tau_1}(x)\in(p_-,p_+)$, we have $W_{\tau_1}\in[p_-,p_+]$. The equalities $W_{\tau_1}=p_-$ and $W_{\tau_1}=p_+$ are impossible because $f_{\tau_1}(W_{\tau_1})=\eta({\tau_1})\in \pa B(x,R_1)$ and $f_{\tau_1}(p_-),f_{\tau_1}(p_+)\in\pa B(x,S_1)$. Thus $W_{\tau_1}\in(p_-,p_+)$.

For $0<a<\pi$, put $A_a=\{z_\theta:0\le\theta\le a\}$. Since $\{\theta_*\le a\}=\{\eta[0,\tau_1]\cap A_a\ne\varnothing\}$ on $\{\tau_1<T_x\}$, $\theta_*$ is $\F_{\tau_1}^{\TL}$-measurable there. Consequently,
$\Gamma=\overline{\{g_{\tau_1}(z_a):a\in\Q,\ 0<a<\theta_*\}}$
is an $\F_{\tau_1}^{\TL}$-measurable random compact set.

Discarding a null event, we may assume that $\widetilde\eta^{\tau_1}$ exists on $\{\tau_1<T_x\}$. By \eqref{fut},
\[ g_{\tau_1}(\eta[\tau_1,t]\cap H_{\tau_1})=\widetilde\eta^{\tau_1}[0,t-\tau_1]\cap\HH,\quad t>\tau_1. \]
Since the restarted trace is continuous and parametrized by half-plane capacity, the times at which it visits $\HH$ are dense. Hence
$\overline{g_{\tau_1}(\eta[\tau_1,t]\cap H_{\tau_1})}=\widetilde\eta^{\tau_1}[0,t-\tau_1]$.
Since taking closures does not change the distance between two sets and both $\widetilde\eta^{\tau_1}[0,t-\tau_1]$ and $\Gamma$ are compact, it follows that $\xi=\tau_1+\inf\{v\ge0:\widetilde\eta^{\tau_1}(v)\in\Gamma\}$.
Since $\Gamma$ is $\F_{\tau_1}^{\TL}$-measurable, the infimum on the RHS is a stopping time for the shifted filtration $(\F_{\tau_1+v}^{\TL})_{v\ge0}$. Thus $\xi$ is an $\F^{\TL}$-stopping time. Since $W_{\tau_1}\in(p_-,p_+)$, the restarted trace stays in the closure of the bounded component of $\HH\sem\Gamma$ up to and including its first visit to $\Gamma$.

On $\{\tau_1<\tau_2\}$, the map $g_{\tau_1}$ is conformal on a neighborhood of $\lin{B(y,R_2)}$. Since $f_{\tau_1}(\Gamma)=\lin\Lambda\subset\pa B(x,S_1)$ and $S_1+R_2<L$, the image $g_{\tau_1}(\lin{B(y,R_2)}\cap\lin\HH)$ is disjoint from $\Gamma$. This image is connected and contains $g_{\tau_1}(y)>p_+$, so it lies in the closure of the unbounded component of $\HH\sem\Gamma$. Thus, by \eqref{fut} and the boundary correspondence on $(b_{\tau_1},\infty)$, $\eta(t)\notin\lin{B(y,R_2)}$ for every finite $t\in[\tau_1,\xi]$.

Work now on $\{\xi<\sigma_1\wedge T_x\}$, and put $u=\widetilde\eta^{\tau_1}(\xi-{\tau_1})\in\Gamma$. Since ${\xi}<T_x$, we have $u\ne p_+$. Let $\lambda$ be the open subarc of $\Lambda$ between $f_{\tau_1}(u)=\eta({\xi})$ and $x+S_1$, with $\lambda=\Lambda$ if $u=p_-$. By the definition of $\xi$, $\lambda$ is disjoint from $\eta[0,{\xi}]$. Since $x+S_1>b_{\xi}$, connectedness gives $\lambda\subset H_{\xi}$. The point $u$ is visited by $\widetilde\eta^{\tau_1}$ for the first time at time ${\xi}-{\tau_1}$. Applying Lemma~\ref{lem:boundary-point-geometry}~(iv) to the restarted trace and using Loewner composition, we see that $g_{\xi}(\lambda)$ is a crosscut joining $W_{\xi}$ to $g_{\xi}(x+S_1)$.

Since $W_{\xi}\le O_{\xi}<g_{\xi}(x-r_1)<g_{\xi}(x+r_1)<g_{\xi}(x+S_1)$, every curve in $\HH$ joining $g_{\xi}(I(x,r_1))$ to $(-\infty,W_{\xi}]$ meets $\lin{g_{\xi}(\lambda)}$. Applying $f_{\xi}$ to its initial portion up to the first such intersection gives a curve joining $I(x,r_1)$ to $\lin\lambda$, with interior in $H_{\xi}$. Since $\lin\lambda\subset\pa B(x,S_1)$, this curve crosses the half-annulus $\{z\in\HH:r_1<|z-x|<S_1\}$. By conformal invariance and the comparison principle for extremal length,
$ d_{\HH}\bigl(g_{\xi}(I(x,r_1)),(-\infty,W_{\xi}]\bigr)\ge\frac1\pi\log\frac{S_1}{r_1}$.
It follows from \cite[Proposition~2.4]{Zhan} that
\begin{equation}\label{eq:boundary-bottleneck} 1\wedge\frac{\operatorname{rad}_{g_\xi(x)}(g_\xi(I(x,r_1)))}{g_\xi(x)-W_{\xi}}\lesssim\frac{r_1}{S_1}. \end{equation}

By the domain Markov property, Lemma~\ref{lem:uniform-one-point}, and \eqref{eq:boundary-bottleneck}, $\PP\{\sigma_1<\infty\mid\F_\xi^{\TL}\}\lesssim\left(\frac{r_1}{S_1}\right)^{|\alpha|}$ on $\{\xi<\sigma_1\wedge T_x\}$. The conditional probability is zero on $\{T_x\le\xi<\sigma_1\}$. Lemma~\ref{lem:uniform-one-point} also implies that
$\PP\{\xi<\infty\}\le\PP\{\tau_1<\infty\}\lesssim\left(\frac{R_1}{M}\right)^{|\alpha|}$.
The tower property proves \eqref{eq:boundary-excursion-one}.

For the remaining two estimates, we first establish a conditional two-point bound. Let ${\zeta}$ be a stopping time. On $\{{\zeta}<\sigma_1\wedge T_x,\ {\zeta}\le\tau_2\}$, put $X=g_\zeta(x)$, $Y=g_{\zeta}(y)$, $q_x=\operatorname{rad}_X(g_{\zeta}(I(x,r_1)))$ and $q_y=\operatorname{rad}_Y(g_{\zeta}(I(y,r_2)))$. By the domain Markov property and Proposition~\ref{prop:boundary-two-point-upper},
\[ \PP\{\sigma_1<\sigma_2<\infty\mid\F_{\zeta}^{\TL}\}\lesssim\left(1\wedge\frac{q_x}{X-W_{\zeta}}\right)^{|\alpha|} \left(1\wedge\frac{q_y}{Y-X}\right)^{|\alpha|}. \]
Since ${\zeta}\le\tau_2$, Lemma~\ref{lem:boundary-point-geometry}~(iii) shows that $g_{\zeta}$ is conformal on $B(y,R_2)$. By Koebe's theorem, $Y-X\ge g_{\zeta}'(y)R_2/4$, and if $r_2<R_2/2$, then $q_y\le4g_{\zeta}'(y)r_2$. Consequently, also using the trivial bound when $r_2\ge R_2/2$,
\begin{equation}\label{eq:boundary-excursion-conditional} \PP\{\sigma_1<\sigma_2<\infty\mid\F_{\zeta}^{\TL}\}\lesssim\left(1\wedge\frac{q_x}{X-W_{\zeta}}\right)^{|\alpha|} \left(1\wedge \frac{r_2}{R_2}\right)^{|\alpha|}. \end{equation}

To prove \eqref{eq:boundary-excursion-two}, put $E=\{\tau_1<\tau_2,\,\xi<\sigma_1\wedge T_x\}$. Since $\{\tau_1<\tau_2\}\in\F_{\tau_1}^{\TL}$ and $\tau_1\le\xi$, we have $E\in\F_\xi^{\TL}$. On $E$, we have $\xi<\tau_2$ since $\eta[\tau_1,\xi]\cap\lin{B(y,R_2)}=\varnothing$, as shown above. Applying \eqref{eq:boundary-excursion-conditional} and \eqref{eq:boundary-bottleneck} at ${\zeta}=\xi$, we obtain
\[ \PP\{\sigma_1<\sigma_2<\infty\mid\F_\xi^{\TL}\}\lesssim\left(\frac{r_1}{S_1}\right)^{|\alpha|}\left(\frac{r_2}{R_2}\right)^{|\alpha|}. \]
Together with $\PP\{\xi<\infty\}\le \PP\{\tau_1<\infty\}\lesssim (R_1/M)^{|\alpha|}$  and the fact that $\sigma_1=\infty$ on $\{T_x\le\xi<\sigma_1\}$, we obtain \eqref{eq:boundary-excursion-two}.

Finally, on $\{\tau_2<\tau_1\wedge T_x\}$, neither $I(x,r_1)$ nor $I(y,r_2)$ has been hit by time $\tau_2$. The deterministic estimate \eqref{boundary-return-image-radius} in the proof of Lemma~\ref{lem:boundary-return}, applied with $r=r_1$ and $R=R_2$, gives, at ${\zeta}=\tau_2$,
\[ 1\wedge\frac{q_x}{X-W_{\zeta}}\lesssim\frac{r_1R_2}{L^2}. \]
On $\{T_x\le\tau_2<\tau_1\}$, we have $\sigma_1=\infty$ by the observation at the beginning of the proof. Thus \eqref{eq:boundary-excursion-conditional} and the one-point bound at $y$ give
\[ \PP\{\tau_2<\tau_1<\sigma_1<\sigma_2<\infty\}\lesssim\left(\frac{R_2}{L+M}\right)^{|\alpha|}\left(\frac{r_1R_2}{L^2}\right)^{|\alpha|}\left(\frac{r_2}{R_2}\right)^{|\alpha|}. \]
Since $L+M>M$, this proves \eqref{eq:boundary-excursion-order}.
\end{proof}

\begin{proposition} \label{lem:quantitative-real-two-point}
For $z\ge w$ and $r>0$, put $Z_r(z)=r^\alpha\ind_{\{z\in S_\pa^r\}}$.
There exist a symmetric Borel measurable function $G_2:(w,\infty)^2\setminus\{x=y\}\to[0,\infty)$ and a $\kappa$-constant $\chi_2\in(0,d)$ such that, for $w<x<y$ and $r_1,r_2>0$,
\begin{equation}\label{eq:quantitative-real-two-point} \left|\EE[Z_{r_1}(x)Z_{r_2}(y)]-G_2(x,y)\right|\lesssim M^\alpha L^\alpha\left(1\wedge\frac{r_1\vee r_2}{M\wedge L}\right)^{\chi_2}. \end{equation}
Moreover,
\begin{equation}\label{eq:real-two-point-G-upper} G_2(x,y)\lesssim M^\alpha L^\alpha. \end{equation}
\end{proposition}

\begin{proof}
Fix $w<x<y$ and put $D=M\wedge L$. With $\chi$ as in \eqref{eq:conditional-real-rate}, set $a=4+2{|\alpha|}/\chi$. Let $\delta\in (0,1/2)$, define
\[ r_*=D\delta^{a},\qquad R_1=D\delta^4,\qquad S_1=D\delta^2,\qquad R_2=L\delta, \]
and pick $0<r_1,r_2\le r_*$.
For now, take $\delta$ sufficiently small. In particular, we require that $r_*<R_1/2$ and that the hypotheses of Lemma~\ref{lem:boundary-excursion-real} hold. We use the notation of that lemma.  Since $R_1\le R_2$, we have $(r_i/R_i)^\chi\le(r_*/R_1)^\chi=\delta^{2{|\alpha|}}$ for $i=1,2$.

Put $E_0=\{\tau_1<\tau_2\}$, and $E=E_0\cap\{\sigma_1<\xi\}$. We first compare $\mathcal G_{\sigma_1}(y)$ with $\mathcal G_{\tau_1}(y)$ on $E$. Here $\tau_1<\sigma_1<\infty$ since $r_1<R_1$. By Lemma~\ref{lem:boundary-point-geometry}~(i) and (ii), $\tau_1<T_x$ and $b_{\sigma_1}\le x+r_1<y$, so $\sigma_1<T_y$. Put $Y=g_{\tau_1}(y)$ and let $U$ be the bounded component of $\HH\sem\Gamma$, where $\Gamma:=\lin{g_{\tau_1}(\Lambda)}$. As shown in the proof of Lemma~\ref{lem:boundary-excursion-real}, $W_{\tau_1}\in\lin U$, $Y>g_{\tau_1}(x+S_1)$, $\sigma_1<\tau_2$, and the restarted trace up to time $\sigma_1-\tau_1$ stays in $\lin U$. The restarted hull is also contained in $\lin U$ since $\HH\sem\lin U$ is connected and unbounded.

Every curve in $\HH$ joining $\lin U$ to $[Y,\infty)$ has a subarc joining $\Gamma$ to $[Y,\infty)$. Under $f_{\tau_1}$ this subarc joins $\lin\Lambda\subset\pa B(x,S_1)$ to $[y,\infty)$ and crosses the half-annulus centered at $x$ with radii $S_1$ and $L$. Hence $d_{\HH}(\lin U,[Y,\infty))\ge\pi^{-1}\log(L/S_1)$. Put $\ell=\operatorname{rad}_{W_{\tau_1}}(\lin U)$. Applying \cite[Proposition~2.4]{Zhan} with reference point $W_{\tau_1}$ gives
$1\wedge\frac{\ell}{Y-W_{\tau_1}}\lesssim S_1/L\le\delta^2$. For sufficiently small $\delta$, it follows that $\ell\lesssim\delta^2(Y-W_{\tau_1})$ and $\ell<(Y-W_{\tau_1})/4$.
Write $h=g_{\sigma_1}\circ f_{\tau_1}$ on the restarted Loewner domain. By \cite[Proposition~2.2~(i) and (ii)]{Zhan}, $|W_{\sigma_1}-W_{\tau_1}|\le2\ell$ and $|h(z)-z|\le3\ell$ throughout this domain. By reflection, $h$ extends analytically to a neighborhood of $\lin{B(Y,(Y-W_{\tau_1})/2)}$, and the same displacement bound holds there. Cauchy's estimate for $h-\id$ gives $|h'(Y)-1|\le\frac{6\ell}{Y-W_{\tau_1}}\lesssim\delta^2$.

Let $\widetilde a$ be the left endpoint of the real interval swallowed by the restarted chain up to time $\sigma_1-\tau_1$. By \cite[Definition~2.1 and Section~2.2]{Zhan}, $V_{\sigma_1}^j=h((V_{\tau_1}^j\wedge\widetilde a)^-)$, where the superscript denotes the left limit. Since the restarted hull is contained in $\lin U$, we have $W_{\tau_1}-\ell\le\widetilde a\le W_{\tau_1}$. Together with $V_{\tau_1}^j\le W_{\tau_1}$, this gives $0\le V_{\tau_1}^j-(V_{\tau_1}^j\wedge\widetilde a)\le\ell$, so the displacement bound for $h$ yields $|V_{\sigma_1}^j-V_{\tau_1}^j|\le4\ell$ for every $j$. Thus, using $Y-V_{\tau_1}^j\ge Y-W_{\tau_1}$ and $\ell\lesssim\delta^2(Y-W_{\tau_1})$, we get
\[ \|\mathbf q_{\sigma_1}(y)-\mathbf q_{\tau_1}(y)\|_\infty\lesssim\delta^2,\qquad \frac{g_{\sigma_1}'(y)}{g_{\sigma_1}(y)-W_{\sigma_1}}=\frac{g_{\tau_1}'(y)}{Y-W_{\tau_1}}(1+O(\delta^2)). \]
Since $F\asymp1$ on $\Delta_m$, Lemma~\ref{lem:F-holder} and \eqref{eq:real-green-observable} give
\begin{equation}\label{eq:real-green-stability} |\mathcal G_{\sigma_1}(y)-\mathcal G_{\tau_1}(y)|\lesssim\delta^{2{|\alpha|}}\mathcal G_{\tau_1}(y)\lesssim L^\alpha\delta^{|\alpha|}\qquad\text{on }E. \end{equation}
Here the second inequality follows from \eqref{eq:real-green-observable-upper} and $R_2=L\delta$.

By definition, $Z_{r_1}(x)=r_1^\alpha\ind_{\{\sigma_1<\infty\}}$ and $Z_{r_2}(y)=r_2^\alpha\ind_{\{\sigma_2<\infty\}}$.
Since $S_\pa\subset\eta$, Lemma~\ref{lem:uniform-one-point} gives
\begin{equation}\label{eq:boundary-Z-one-point} \EE[Z_r(z)]\lesssim(z-w)^\alpha,\qquad z>w,\quad r>0. \end{equation}
Since $\sigma_1<\tau_2$ on $E$, \eqref{eq:conditional-real-rate} and \eqref{eq:real-green-stability} give, on this event,
\[ \left|\EE[Z_{r_2}(y)\mid\F_{\sigma_1}^\TL]-\mathcal G_{\tau_1}(y)\right|\lesssim R_2^\alpha\delta^{2{|\alpha|}}+L^\alpha\delta^{|\alpha|}\lesssim L^\alpha\delta^{|\alpha|}. \]
Since  $E=\{\tau_1<\tau_2\}\cap\{\sigma_1<\xi\}\in  \F^{\TL}_{\sigma_1}$ and $Z_{r_1}(x)$ is $\F^{\TL}_{\sigma_1}$-measurable, using \eqref{eq:boundary-Z-one-point} and the tower property, we get
$$\EE[\ind_E Z_{r_1}(x)Z_{r_2}(y)]=\EE[\ind_E Z_{r_1}(x)\mathcal G_{\tau_1}(y)]+O(M^\alpha L^\alpha\delta^{|\alpha|}). $$

We may drop $\ind_E$ on the left and replace $\ind_E$  by $\ind_{E_0}$ on the right at the same cost. Indeed, as observed at the beginning of the proof of Lemma~\ref{lem:boundary-excursion-real}, $\sigma_1<\sigma_2$ whenever $\sigma_1<\infty$. On $E^c\cap\{\sigma_1<\sigma_2<\infty\}$, either $\tau_2<\tau_1<\sigma_1$ or both $\tau_1<\tau_2$ and $\xi<\sigma_1$. Hence, by \eqref{eq:boundary-excursion-two} and \eqref{eq:boundary-excursion-order},
\[ \EE[\ind_{E^c}Z_{r_1}(x)Z_{r_2}(y)]\lesssim M^\alpha L^\alpha\left[\left(\frac{R_1L}{S_1R_2}\right)^{|\alpha|}+\left(\frac{R_2}{L}\right)^{|\alpha|}\right]\lesssim M^\alpha L^\alpha\delta^{|\alpha|}. \]
Here $\tau_1=\tau_2<\infty$ is impossible since the two outer discs are disjoint, and $\sigma_1=\xi<\infty$ is impossible since $\eta(\xi)\in\lin\Lambda\subset\pa B(x,S_1)$ whenever $\xi<\infty$.
By \eqref{eq:boundary-excursion-one} and $\mathcal G_{\tau_1}(y)\lesssim R_2^\alpha$ (by \eqref{eq:real-green-observable-upper}) on $E_0$,
\[ \EE[\ind_{E_0\sem E}Z_{r_1}(x)\mathcal G_{\tau_1}(y)]\lesssim M^\alpha R_2^\alpha(R_1/S_1)^{|\alpha|}=M^\alpha L^\alpha\delta^{|\alpha|}. \]
On $E_0$ we have $\tau_1<\tau_{R_1/2}(x)$. Applying \eqref{eq:conditional-real-rate} at $\tau_1$ with outer radius $R_1/2$ gives
\[ \left|\EE[Z_{r_1}(x)\mid\F_{\tau_1}^\TL]-\mathcal G_{\tau_1}(x)\right|\lesssim R_1^\alpha\delta^{2|\alpha|}\qquad\text{on }E_0. \]
Define $A_\delta=\EE[\ind_{E_0}\mathcal G_{\tau_1}(x)\mathcal G_{\tau_1}(y)]$, which is independent of $r_1,r_2$ for fixed $\delta$. Since $E_0\in\F_{\tau_1}^\TL$, $\mathcal G_{\tau_1}(y)\lesssim R_2^\alpha$ on $E_0$, and $\PP(E_0)\le\PP\{\tau_1<\infty\}\lesssim(R_1/M)^{|\alpha|}$, the tower property gives
\[ \left|\EE[\ind_{E_0}Z_{r_1}(x)\mathcal G_{\tau_1}(y)]-A_\delta\right|\lesssim\PP(E_0)R_1^\alpha R_2^\alpha\delta^{2|\alpha|}\lesssim M^\alpha L^\alpha\delta^{|\alpha|}. \]
Combining these estimates and using $\delta^{|\alpha|}=(r_*/D)^{|\alpha|/a}$, we obtain
\begin{equation}\label{eq:two-point-common-rate}  |\EE[Z_{r_1}(x)Z_{r_2}(y)]-A_\delta |\lesssim M^\alpha L^\alpha(r_*/D)^{{|\alpha|}/a}. \end{equation}

Since \eqref{eq:two-point-common-rate} holds uniformly for $0<r_1,r_2\le r_*$ with the same $A_\delta$, the expectations form a Cauchy family as both radii tend to zero independently. Denote the limit by $G_2(x,y)$ and extend it symmetrically. Joint measurability of $Z_r(z)$ in the sample point and $z$ gives Borel measurability of $G_2$ by taking $r_1=r_2=1/n$. Letting both radii tend to zero in \eqref{eq:two-point-common-rate} with $r_*$ fixed gives the same bound for $|G_2(x,y)-A_\delta|$. Taking $r_*=r_1\vee r_2$, so that $\delta=(r_*/D)^{1/a}$, we obtain the bound in \eqref{eq:quantitative-real-two-point} with exponent $|\alpha|/a$ whenever $r_*/D$ is sufficiently small.

Finally, Proposition~\ref{prop:boundary-two-point-upper} gives $\EE[Z_{r_1}(x)Z_{r_2}(y)]\lesssim M^\alpha L^\alpha$ for all $r_1,r_2>0$. Passing to the limit proves \eqref{eq:real-two-point-G-upper}, and these two bounds give the bound in \eqref{eq:quantitative-real-two-point} with exponent $|\alpha|/a$ for the remaining radii. Thus we may take $\chi_2=\min\{|\alpha|/a,d/2\}$.
\end{proof}

\subsection{Construction of the Minkowski content measure}\label{sec:mcm-construction}
\begin{proposition}\label{prop:boundary-minkowski}
There exists a random Radon measure $\mu_\eta$ on $[w,\infty)$ such that almost surely $\mu_\eta$ is an atomless MCM of $S_\pa$ and $\mu_r\to\mu_\eta$ vaguely as $r\downarrow0$.

With $\chi_2$ as in Proposition~\ref{lem:quantitative-real-two-point}, for all $A,r>0$ and every compact interval $I\subset[w,w+A]$, we have
\begin{equation}\label{eq:mcm-approx-L2-rate} \EE\!\left[(\mu_r(I)-\mu_\eta(I))^2\right]\lesssim A^{2d-\chi_2}r^{\chi_2} \end{equation}
and
\begin{equation}\label{eq:boundary-minkowski-first} \EE[\mu_\eta(I)]= {c_\kappa^\R} \int_I (x-w)^\alpha \frac{F(\mathbf q_0(x))}{F(\mathbf1)}\,dx. \end{equation}
\end{proposition}
\begin{proof}
For every compact interval $I\subset[w,\infty)$, we have $\mu_r(I)=\int_I Z_r(x)\,dx$. Fix $A>0$ and $I\subset[w,w+A]$. For $r,s>0$, put $\varepsilon=r\vee s$. Expanding $\EE[(\mu_r(I)-\mu_s(I))^2]$ as a double integral and applying \eqref{eq:quantitative-real-two-point} to the four terms, we see that the contributions of $G_2$ cancel. Hence, by symmetry and the change of variables $u=x-w$ and $v=y-x$,
\begin{equation}\label{eq:boundary-minkowski-L2-rate} \EE[(\mu_r(I)-\mu_s(I))^2]\lesssim\int_0^A\int_0^{A-u}u^\alpha v^\alpha\left(1\wedge\frac{\varepsilon}{u\wedge v}\right)^{\chi_2}\,dv\,du\lesssim A^{2d-\chi_2}\varepsilon^{\chi_2}. \end{equation}
The last inequality follows from $(u\wedge v)^{-\chi_2}\le u^{-\chi_2}+v^{-\chi_2}$ and $\chi_2<d=1+\alpha$. Thus $\mu_r(I)$ converges in $L^2$ as $r\downarrow0$ to a nonnegative random variable $Y(I)$. Letting $s\downarrow0$ in \eqref{eq:boundary-minkowski-L2-rate} gives
\begin{equation}\label{eq:boundary-minkowski-L2-limit} \EE[(\mu_r(I)-Y(I))^2]\lesssim A^{2d-\chi_2}r^{\chi_2}. \end{equation}
Moreover, by \eqref{eq:quantitative-real-two-point} and \eqref{eq:real-two-point-G-upper},
\begin{equation}\label{eq:boundary-minkowski-second-moment} \EE[Y(I)^2]=\lim_{r\downarrow0}\EE[\mu_r(I)^2]\lesssim\int_{I^2\cap\{x<y\}}(x-w)^\alpha(y-x)^\alpha\,dx\,dy\lesssim |I|^d\int_I(x-w)^\alpha\,dx. \end{equation}

Let $\mathcal I$ be the collection of compact intervals with endpoints in $w+\Q_{\ge0}$. Put $r_n=e^{-\sqrt n}$ for $n\ge1$. Since $\sum_n r_n^{\chi_2}<\infty$, \eqref{eq:boundary-minkowski-L2-limit} and the Borel--Cantelli lemma give $\mu_{r_n}(I)\to Y(I)$ almost surely simultaneously for all $I\in\mathcal I$. For $r_{n+1}\le r\le r_n$, the monotonicity of $S_\pa^r$ in $r$ gives
\[ \left(\frac{r_n}{r_{n+1}}\right)^\alpha\mu_{r_{n+1}}(I)\le\mu_r(I)\le\left(\frac{r_{n+1}}{r_n}\right)^\alpha\mu_{r_n}(I). \]
Since $r_{n+1}/r_n\to1$, on the same event $\mu_r(I)\to Y(I)$ as $r\downarrow0$ for all $I\in\mathcal I$.

Put $\Phi_r(x)=\mu_r([w,x])$ for $x\ge w$. We show that almost surely $\Phi_r$ converges locally uniformly as $r\downarrow0$. Fix an integer $N\ge1$. For $n\ge1$, put $x_{n,k}=w+k2^{-n}$ for $0\le k\le N2^n$ and $I_{n,k}=[x_{n,k-1},x_{n,k}]$ for $1\le k\le N2^n$. By \eqref{eq:boundary-minkowski-second-moment},
\[ \EE\!\left[\max_{1\le k\le N2^n}Y(I_{n,k})^2\right]\le\sum_{k=1}^{N2^n}\EE[Y(I_{n,k})^2]\lesssim 2^{-nd}\int_w^{w+N}(x-w)^\alpha\,dx\lesssim 2^{-nd}N^d. \]
Since $d>0$, summing over $n$ gives a.s.\ $\max_{1\le k\le N 2^n} Y(I_{n,k})\to0$, as $n\to\infty$, for all $N\in\N$.

Work on the common event of probability one. On each $I_{n,k}$, $\Phi_r$ lies between its two endpoint values, which converge as $r\downarrow0$ and whose difference tends to $Y(I_{n,k})$. Thus, for each fixed $N$ and $n$,
\[ \limsup_{r,s\downarrow0}\sup_{w\le x\le w+N}|\Phi_r(x)-\Phi_s(x)|\le\max_{1\le k\le N2^n}Y(I_{n,k}). \]
Letting $n\to\infty$ proves the asserted locally uniform convergence. The limit $\Phi$ is continuous and nondecreasing, with $\Phi(w)=0$. Let $\mu_\eta$ be the atomless Radon measure on $[w,\infty)$ determined by $\mu_\eta([w,x])=\Phi(x)$. Set $\mu_\eta=0$ off this event. This defines a random measure since its values on $[w,x]$ for $x\in w+\Q_{\ge0}$ are measurable. On the same event, $\mu_r(I)\to\mu_\eta(I)$ for every compact interval $I\subset[w,\infty)$, and hence $\mu_r\to\mu_\eta$ vaguely by approximation of continuous functions of compact support by step functions.

Extend the measures by zero to $\R$, which preserves vague convergence. For any $f\in C_c(\R)$ with support disjoint from $S_\pa$, we have $\int f\,d\mu_r=0$ for all sufficiently small $r$ since $S_\pa$ is closed. Thus $\mu_\eta$ is carried by $S_\pa$. To verify \eqref{paSK}, let $K\subset S_\pa$ be a nonempty compact set with $\mu_\eta(\pa_{S_\pa}K)=0$, and put $U=K\sem \pa_{S_\pa}K$. Define the bounded open set
$ V=\{x\in \R:\dist(x,K)<1\wedge\dist(x,S_\pa\sem U)\}$. Then $U\subset V$ and $S_\pa^r\cap V\subset K^r$ for every $r>0$. Since $\L^1(K^r\cap(-\infty,w))\le r$,   we have
\[ \mu_r(V)\le r^\alpha\L^1(K^r)\le\mu_r(K^\delta)+r^d,\qquad 0<r<\delta. \]
By the Portmanteau theorem, for any $\delta>0$,
\[ \mu_\eta(U)\le\liminf_{r\downarrow0}r^\alpha\L^1(K^r)\le\limsup_{r\downarrow0}r^\alpha\L^1(K^r)\le\mu_\eta(K^\delta). \]
Letting $\delta\downarrow0$ and using $\mu_\eta(U)=\mu_\eta(K)$ gives $\Cont_d^\R(K)=\mu_\eta(K)$. Thus $\mu_\eta$ is an MCM of $S_\pa$. In particular, $\Cont_d^\R(S_\pa\cap I)=\mu_\eta(I)$ for every compact interval $I\subset[w,\infty)$, since $\pa_{S_\pa}(S_\pa\cap I)\subset\pa I$ and $\mu_\eta$ is atomless.

Finally, for each fixed compact interval $I\subset[w,\infty)$, we have $\mu_\eta(I)=Y(I)$ almost surely by uniqueness of the limit in probability. Thus \eqref{eq:boundary-minkowski-L2-limit} gives \eqref{eq:mcm-approx-L2-rate}. Since $\alpha>-1$, \eqref{eq:boundary-Z-one-point} allows us to apply dominated convergence to the RHS of $\EE[\mu_r(I)]=\int_I\EE[Z_r(x)]\,dx$. Letting $r\downarrow0$ and using Theorem~\ref{thm:real} and the $L^2$ convergence of $\mu_r(I)$ gives \eqref{eq:boundary-minkowski-first}.
\end{proof}

\begin{proof}[Proof of Theorem~\ref{thm:boundary-minkowski-intro}]
By Proposition~\ref{prop:boundary-minkowski}, almost surely $S_\pa$ has an atomless MCM $\mu_\eta$ and $\mu_\eps(I)\to\mu_\eta(I)$ simultaneously for all compact intervals $I\subset[w,\infty)$. For $I=[a,b]$, put $E_\eps=(S_\pa\cap I)^\eps$ and $D_\eps=S_\pa^\eps\cap I$. We have $E_\eps\sem D_\eps\subset[a-\eps,a)\cup(b,b+\eps]$ and $D_\eps\sem E_\eps\subset[a,a+\eps]\cup[b-\eps,b]$. Each difference has length at most $2\eps$. Hence
$|\eps^\alpha\L^1((S_\pa\cap I)^\eps)-\mu_\eps(I) |=\eps^\alpha |\L^1(E_\eps)-\L^1(D_\eps) |\le2\eps^d$.
This proves the asserted almost sure convergence. Combining the preceding bound with \eqref{eq:mcm-approx-L2-rate} and using $\eps^{2d}\le A^{2d-\chi_2}\eps^{\chi_2}$ for $0<\eps\le A$ yields \eqref{eq:mcm-main-L2-rate}.
In particular, the convergence holds in $L^2$ for each fixed $I$. Finally, \eqref{EmuI} follows from \eqref{eq:boundary-minkowski-first} and the definition of $\mathbf q_0(x)$.
\end{proof}

\section*{Use of artificial intelligence}
The author used models in the GPT-6 family to explore proof ideas, locate relevant references, and assist with the exposition. The author simplified the proofs, reorganized the arguments, revised the exposition, carefully checked the mathematical details, and reviewed the final manuscript. The author takes full responsibility for its contents.

\end{document}